\pdfoutput=1

\documentclass[preprint,12pt,authoryear,3p]{elsarticle}

\usepackage{amssymb}
\usepackage{amsmath}
\usepackage{amsthm}
\usepackage{bm}
\usepackage[ruled,linesnumbered]{algorithm2e}
\usepackage{multirow}
\usepackage{booktabs}
\usepackage[table]{xcolor}
\usepackage{adjustbox}
\usepackage{url}
\usepackage{hyperref}
\usepackage{tikz}
\usetikzlibrary{arrows.meta,shapes.geometric,fit,backgrounds,calc}

\renewcommand{\mathsf}[1]{\text{\textsf{#1}}}

\newtheorem{theorem}{Theorem}
\newtheorem{lemma}{Lemma}
\newtheorem{corollary}{Corollary}
\newtheorem{proposition}{Proposition}

\newenvironment{theoremrepeat}[1]{%
  \begingroup
  \renewcommand{\thetheorem}{\ref{#1}}%
  \begin{theorem}%
}{%
  \end{theorem}
  \endgroup
}

\newenvironment{corollaryrepeat}[1]{%
  \begingroup
  \renewcommand{\thecorollary}{\ref{#1}}%
  \begin{corollary}%
}{%
  \end{corollary}
  \endgroup
}

\usepackage{amssymb}
\usepackage{amsmath}

\journal{Computers \& Operations Research}

\begin{document}

\begin{frontmatter}

\cortext[cor1]{Corresponding author.}

\title{Stabilizing Column Generation via Dual Solution Prediction and Refinement}

\author[rmit]{Hongjie Xu\corref{cor1}}
\ead{s3880497@student.rmit.edu.au}

\author[latrobe]{Yuan Sun}
\ead{yuan.sun@latrobe.edu.au}

\author[rmit]{Xiaodong Li}
\ead{xiaodong.li@rmit.edu.au}

\author[monash]{Andreas Ernst}
\ead{andreas.ernst@monash.edu}

\author[msu]{Kalyanmoy Deb}
\ead{kdeb@egr.msu.edu}

\affiliation[rmit]{organization={School of Computing Technologies, RMIT University},
            country={Australia}}
\affiliation[latrobe]{organization={La Trobe Business School, La Trobe University},
            country={Australia}}
\affiliation[monash]{organization={School of Mathematical Sciences, Monash University},
            country={Australia}}
\affiliation[msu]{organization={Department of Electrical and Computer Engineering, Michigan State University},
            country={United States}}

\begin{abstract}
Column generation (CG) is a powerful technique for solving combinatorial optimization problems; however, it often suffers from dual instability that slows convergence. A common remedy is to add a penalty term to the objective that discourages dual solutions from straying too far from a good estimate. In this paper, we leverage this idea by formulating dual prediction as a regression problem and employing machine learning for this task. To further improve the effectiveness of machine learning predictions, we design a refinement mechanism that adjusts any infeasible prediction so that it becomes feasible in the current dual space. Specifically, when a machine learning prediction is infeasible, we project it onto the boundary of the feasible dual region, thereby obtaining the closest feasible alternative. In addition, we develop an adaptive strategy whose stabilization strength is bounded by the optimality gap, reflecting the current progress of CG. We evaluate our approach, termed Refined Column Generation (RCG), on three combinatorial optimization problems, comparing two machine learning models. Computational results demonstrate that RCG can substantially accelerate CG and perform competitively against several state-of-the-art stabilization methods.
\end{abstract}

\begin{keyword}
Machine Learning \sep Column Generation \sep Combinatorial Optimization
\end{keyword}

\end{frontmatter}

\section{Introduction}

Column generation (CG) is a widely used approach for solving combinatorial optimization problems~(COPs) via an extensive formulation that involves a very large number of variables (or columns)~\citep{vanderbeck2005implementing,lubbecke2005selected}. It starts by solving a restricted master problem~(RMP), in which only a small subset of columns is included, and then iteratively generates and adds new columns as needed. CG is especially well-suited to problems with a decomposable structure, such as graph coloring~\citep{malaguti2011exact,enhanceYZ}, bin packing~\citep{BPPC,hongjie1}, and vehicle routing~\citep{chabrier2006vehicle}.  

However, CG often encounters primal degeneracy in the RMP, which leads to multiple optimal dual solutions. Solvers usually return an arbitrary optimal dual solution for column pricing, even though the associated Lagrangian bounds can differ~\citep{lubbecke2005selected}. As a result, the Lagrangian bound often fluctuates considerably, indicating that the quality of the dual solution does not improve in a stable manner as CG proceeds. Another difficulty arising from primal degeneracy is that it typically requires several CG iterations to cut off the set of optimal dual solutions in the dual space, causing the primal bound to stagnate and remain unchanged for several iterations.

To mitigate these issues, several stabilization techniques have been introduced. One common approach augments the objective function with a penalty term that restricts the variation of the dual variables and attracts the dual solution towards a chosen reference point~\citep{DuSCG}. Estimating a high-quality dual solution as the reference point is key to this method, and recent research has used machine learning (ML) for this task~\citep{kraul2023scg, shenadaptive}. Specifically, \citet{kraul2023scg} design a feed-forward neural network to predict the optimal dual solution and demonstrate that this can enhance the stabilization of CG when solving the cutting stock problem. \citet{shenadaptive} take a step further and show that combining ML-based prediction with adaptive strength for stabilization can further improve CG. 

Despite the promise of these initial attempts, several challenges remain. First, ML models trained on historical data may not generalize well to unseen instances, resulting in inaccurate predictions. Such inaccurate predictions may be dual-infeasible, in the sense that they violate certain dual constraints generated during the CG process. Using a dual-infeasible estimate as the reference point can hinder the convergence of CG. Furthermore, it is crucial to adaptively tune the strength of stabilization. At the start of CG, using a large penalty can help the dual solution rapidly move toward a good ML prediction. However, in later CG iterations, when the current dual solution obtained from the RMP is more accurate than the ML prediction, a smaller penalty is preferable. The adaptive strategy proposed by \citet{shenadaptive} is a promising step in this direction but is limited to problems with uniform column costs (e.g., the graph coloring problem).

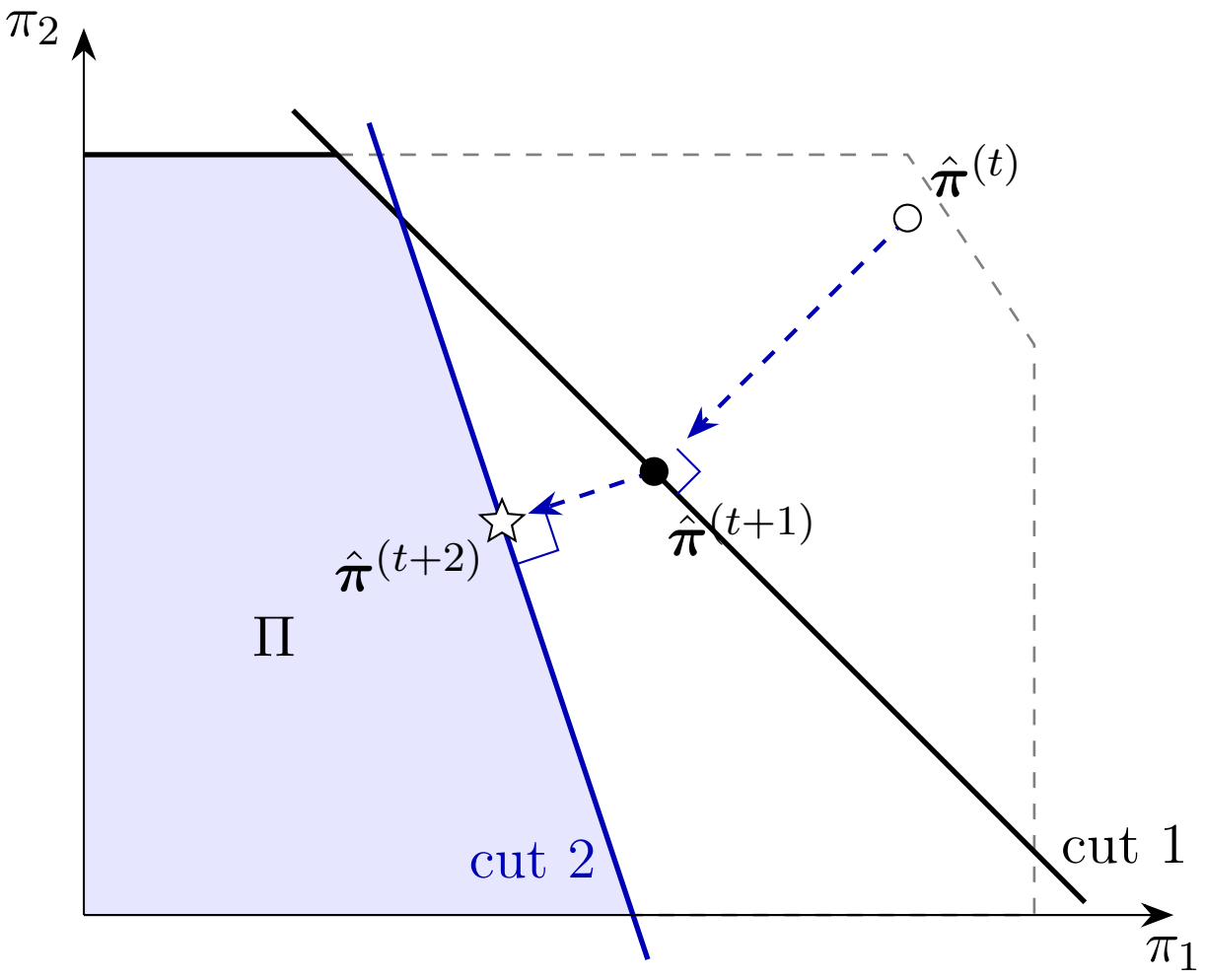
\begin{figure}[!tb]
    \centering
    \begin{tikzpicture}[x=0.85cm, y=0.85cm, >={Stealth[length=2.2mm]}, font=\small,
    removed/.style={dashed, gray, line width=0.5pt},
    cut/.style={line width=1pt},
    proj/.style={->, dashed, blue!70!black, line width=0.8pt},
    rightangle/.style={blue!70!black, line width=0.4pt}]

  \fill[blue!10] (0,0) -- (13/3,0) -- (2.5,5.5) -- (2,6) -- (0,6) -- cycle;
  \draw[cut] (0,6) -- (2,6);
  \node at (1.5,2.2) {$\Pi$};

  \draw[removed] (2,6) -- (6.5,6) -- (7.5,4.5) -- (7.5,0) -- (13/3,0);

  \draw[cut] (1.65,6.35) -- (7.9,0.1)
      node[pos=0.96, above right, inner sep=1pt] {cut 1};
  \draw[cut, blue!70!black] (2.25,6.25) -- (4.45,-0.35)
      node[pos=0.88, left, inner sep=3pt] {cut 2};

  \draw[->] (0,0) -- (8.6,0) node[below] {$\pi_1$};
  \draw[->] (0,0) -- (0,7)   node[left]  {$\pi_2$};

  \coordinate (p0) at (6.5,5.5);
  \coordinate (p1) at (4.5,3.5);
  \coordinate (p2) at (3.3,3.1);
  \draw[proj] (p0) -- ($(p1)!0.13!(p0)$);
  \draw[proj] (p1) -- ($(p2)!0.17!(p1)$);

  \draw[rightangle] ($(p1)+(0.18,0.18)$) -- ($(p1)+(0.36,0)$) -- ($(p1)+(0.18,-0.18)$);
  \draw[rightangle] ($(p2)+(0.3320,0.1107)$) -- ($(p2)+(0.4427,-0.2213)$)
                    -- ($(p2)+(0.1107,-0.3320)$);

  \node[circle, draw, fill=white, inner sep=1.8pt] at (p0) {};
  \node[circle, draw, fill=black, inner sep=1.8pt] at (p1) {};
  \node[star, star points=5, star point ratio=2.2, draw, fill=white, inner sep=1.4pt] at (p2) {};
  \node[above right] at (p0) {$\hat{\boldsymbol{\pi}}^{(t)}$};
  \node[below right, inner sep=1pt] at ($(p1)+(0.05,-0.2)$) {$\hat{\boldsymbol{\pi}}^{(t+1)}$};
  \node[below left, inner sep=3pt] at (p2) {$\hat{\boldsymbol{\pi}}^{(t+2)}$};
\end{tikzpicture}
    \caption{Illustration of the refinement mechanism for adjusting infeasible ML predictions in a 2D dual space. As new columns are added to the primal master problem throughout the CG iterations, they impose additional constraints on the dual. This shrinks the feasible dual region $\Pi$, potentially rendering the previous ML-based dual prediction infeasible.
    When this occurs, projection is applied to obtain a substitute solution that remains feasible while staying closest to the previous ML-based prediction (as seen in the projection of $\hat{\boldsymbol{\pi}}^{(t)}$ to $\hat{\boldsymbol{\pi}}^{(t+1)}$ and then to $\hat{\boldsymbol{\pi}}^{(t+2)}$ over two CG iterations).}
    \label{fig:projection}
\end{figure}

In this paper, we propose an enhanced stabilization approach, namely Refined Column Generation (RCG), to tackle these two challenges. First, we introduce a refinement mechanism to ensure that the reference point used for stabilization remains feasible for the relaxed dual problem throughout the CG process. Specifically, whenever the dual solution predicted by ML violates any dual constraints generated during the CG iterations, we produce a substitute solution by projecting it onto the current feasible dual region (see Figure~\ref{fig:projection}). This substitute solution satisfies all existing dual constraints while staying closest to the current reference point. Second, we develop a generic adaptive strategy for tuning the strength of stabilization, which can be applied to broad classes of optimization problems, even when column costs are non-uniform (e.g., vehicle routing problems). We show that the penalty is bounded by the optimality gap, which implies that the stabilization strength naturally diminishes as the solution converges to optimality. We showcase the broad applicability of our method on three COPs, comparing two ML models for dual prediction, and empirically show that it can substantially accelerate CG and achieve performance competitive with several state-of-the-art stabilization techniques.

The remainder of this paper is structured as follows. Section~\ref{sec:background} reviews the background and related work. Section~\ref{sec:approach} introduces the proposed RCG method. Section~\ref{sec:application} describes its application to three COPs, and Section~\ref{sec:exp} presents the computational results. Finally, Section~\ref{sec:conclusion} concludes the paper. 

\section{Background and Related Work}\label{sec:background}

This section provides an introduction to CG and a brief overview of prior work on stabilization methods for CG, as well as on the use of ML in combinatorial optimization. 

\subsection{Column Generation} 

CG is a powerful technique for solving optimization problems with extensive formulations that involve a prohibitively large number of variables (or columns). Consider the following master problem (MP) formulation:
{
\setlength{\abovedisplayskip}{0pt}
\setlength{\belowdisplayskip}{0pt}
\begin{subequations}\label{eq:cg}
\begin{align}
\min \quad & \sum_{j \in \mathcal{J}} c_j x_j \\
\text{s.t.} \quad & \sum_{j \in \mathcal{J}} a_{ij} x_j \geq b_i, & \forall i \in \mathcal{V}, \label{eq:cgineq}\\
& x_j \geq 0, & \forall j \in \mathcal{J},
\end{align}
\end{subequations}
}

\noindent where $\mathbf{x} \in \mathbb{R}^{|\mathcal{J}|}$ is the vector of decision variables, $\mathbf{c} \in \mathbb{R}^{|\mathcal{J}|}$ is the cost vector, $\mathbf{A} \in \mathbb{R}^{|\mathcal{V}| \times |\mathcal{J}|}$ is the constraint matrix, and $\mathbf{b} \in \mathbb{R}^{|\mathcal{V}|}$ is the vector of right-hand-side values. Each column $\mathbf{a}_j$ of the constraint matrix corresponds to a variable $x_j$; for brevity, we will refer to variables simply as columns henceforth. Throughout, we consider $a_{ij} \geq 0$, $b_i \geq 0$, and $c_j > 0$, which hold for the set covering master problems considered in this paper.

In an extensive formulation, the number of columns $|\mathcal{J}|$ is typically too large to enumerate explicitly. Consequently, CG begins by solving an RMP that includes only a small subset $J \subseteq \mathcal{J}$ of all columns and then iteratively generates additional columns as needed. In each CG iteration, the RMP is solved using a standard linear programming solver, such as Gurobi~\citep{gurobi}, to obtain an optimal dual solution $\boldsymbol{\pi} \in \mathbb{R}^{|\mathcal{V}|}$ associated with constraints~\eqref{eq:cgineq}. These dual variable values, often interpreted as ``shadow prices,'' are used to compute the reduced cost ($\lambda$) of columns not currently in the RMP. To identify promising columns, CG solves a pricing subproblem: $\lambda^* = \min_{j \in \mathcal{J}} \{c_j - \sum_{i \in \mathcal{V}}\pi_i a_{ij}\}$. If the subproblem identifies one or more columns with a negative reduced cost ($\lambda^* < 0$), they can be added to the set $J$, and the RMP is re-solved. This process repeats until no columns with negative reduced costs exist, at which point the current RMP solution is provably optimal for the original master problem. 

\subsection{Stabilizing Column Generation} 

CG often suffers from dual instability, in the sense that the dual solutions vary greatly or even oscillate in the dual space over the course of the CG iterations. Such drastic changes in dual solutions can lead to the generation of ineffective columns when low-quality duals are used for column pricing, which hinders the convergence of CG. Many stabilization techniques have been proposed to mitigate this issue~\citep{lubbecke2010column}, and we briefly review several representative methods below.

First, \textit{dual smoothing} is a class of methods that generate a more stable dual solution for column pricing by computing a convex combination of the current RMP dual solution and a stability center. The effectiveness of smoothing depends on the choice of the stability center and the strategy used to update the smoothing parameter~\citep{wentges1997weighted, neame2000nonsmooth, BRUNNER2014137}. The method proposed by~\citet{Pessoa2018} introduces an adaptive technique to iteratively adjust the smoothing parameter based on the information retrieved from the pricing subproblem. 

\textit{Centralization} is another common stabilization technique designed to identify an interior dual point for column pricing, avoiding extreme points that are often susceptible to oscillations. For example, \citet{rousseauInteriorPointStabilization2007a} propose an interior point method that stabilizes the dual solution by averaging several dual extreme points. Similarly, other approaches utilize centers of the dual feasible region, such as the analytic center~\citep{GoffinJ.L1992DaNO} or the Chebyshev center~\citep{LEE20112251}, to guide the pricing subproblem.

A third class of techniques, \textit{limitation}, restricts the movement of dual solutions~\citep{marsten1975boxstep, gschwind2017stabilized}. The box-step method, for example, restricts dual solutions within upper and lower bounds, creating a ``box'' around the previous dual solution. The method maximizes the dual objective over the intersection of the dual feasible region and this box. If the resulting optimal dual solution is found on the boundary of the box, the box is re-centered along the indicated direction. If the optimum is strictly inside the box, the maximum has been found.

Finally, \textit{penalization} is a well-established class of methods that stabilize the dual solution by penalizing its deviation from a reference point~\citep{DuSCG}. The original implementation uses the dual solution from the previous iteration as the reference point to smooth the transitions between successive CG iterations~\citep{DuSCG}. More recently, ML-based predictions have been used to provide high-quality reference points~\citep{kraul2023scg, sugishita2024use, shenadaptive}. Unlike the box-step approach, which imposes hard constraints on the dual space, the \textit{penalization} approach offers greater flexibility by allowing dual variables to exceed boundaries at a cost. Therefore, we adopt the penalization framework for this study.

\subsection{ML for Combinatorial Optimization}

In recent years, many studies have used ML to develop various methods for tackling COPs~\citep{bengio2021machine, mazyavkina2021reinforcement}. Compared with conventional methods, ML models can automatically learn underlying patterns from historical data of solved COP instances, allowing the trained ML models to be applied to unseen problem instances. 

In particular, solution prediction has emerged as a powerful approach in which an ML model is trained to predict high-quality solutions that can be used to warm-start or guide a conventional optimization algorithm~\citep{li2018combinatorial, usingstatistical, ding2020accelerating, zhangNLocal, hongjie1}. This approach typically presumes that a collection of problem instances has already been solved to optimality. An ML model is then trained to learn a mapping from features of the decision variables to their corresponding optimal values. For example, in the bin packing problem, an ML model can be trained to predict whether a given item should be included in the optimal packing pattern, using relevant features such as the weight of the item and the capacity of the bin.

The success of solution prediction hinges on the effective feature representation of decision variables. Since many COPs can be naturally formulated as graph-based problems, graph neural networks (GNNs) are one of the most widely used approaches for learning feature representations in COPs~\citep{li2018combinatorial, selsam2018learning, zhangNLocal, ding2020accelerating, selsamSAT2019}. GNNs can represent decision variables, such as vertices or edges, by incorporating information from neighboring variables, which is naturally derived from the structure of graph-based problems. Alternatively, as demonstrated by~\citet{sun2021generalization, enhanceYZ}, statistical measures can be used as features to directly characterize decision variables. These features are often computed based on a variable's frequency of appearance within a set of randomly sampled (or heuristically generated) solutions and their corresponding objective function values.

For an unseen COP instance, the trained ML model can be used to predict the values of decision variables in the optimal solution. The ML prediction can be used to reduce the size of the original optimization problem or guide a search algorithm to find high-quality solutions. The methods proposed by~\citet{sun2021generalization, ding2020accelerating} focus on fixing some decision variables to their predicted values to reduce the size of the search space. In~\citet{selsamSAT2019} and \citet{li2018combinatorial}, ML predictions are used to guide a tree search algorithm, prioritizing nodes (sub-problems) that are more likely to contain optimal solutions. ML prediction can also be used to sample high-quality solutions, boosting the performance of CG and branch-and-price~\citep{enhanceYZ, hongjie1}. 

Solution prediction has been applied to stabilize CG \citep{kraul2023scg, shenadaptive}, a direction that is highly relevant to this work. Specifically, \citet{kraul2023scg} predict optimal dual solutions for the cutting stock problem and penalize dual solutions that deviate from these ML-based predictions. This creates a ``basin-of-attraction'' effect, attracting dual values toward the predicted solution. Their study demonstrates that a feed-forward neural network trained on basic problem attributes can achieve high-quality dual estimates. More recently, \citet{shenadaptive} introduce an adaptive strategy to dynamically adjust the stabilization strength based on the progress of the CG algorithm, achieving significant performance gains on the graph coloring problem. Building on these studies, our approach enhances the quality of ML predictions through a refinement mechanism and generalizes the adaptive stabilization strategy for broader application. 

\section{Approach}\label{sec:approach}

\begin{figure}[!tb]
\centering
\begin{tikzpicture}[font=\footnotesize, >={Stealth[length=2mm]},
    block/.style={draw, rounded corners=2pt, fill=white, align=center,
                  text width=27mm, minimum height=11mm, inner sep=3pt},
    ml/.style={block, fill=blue!12},
    terminal/.style={block, rounded corners=5.5mm, fill=green!14, text width=14mm},
    group/.style={draw=gray, dashed, rounded corners=4pt, fill=gray!6, inner sep=6pt},
    flow/.style={->, line width=0.6pt},
    lbl/.style={font=\scriptsize, inner sep=1.5pt}]

  \node[block] (feat) at (0,0)    {Instance features $\mathbf{x}$};
  \node[ml]    (ml)   at (0,-1.8) {ML predictor\\$\hat{\boldsymbol{\pi}} = f_{\theta}(\mathbf{x})$};

  \node[ml]    (proj) at (3.9,-1.8) {Project $\hat{\boldsymbol{\pi}}$ onto\\dual feasible region\\of columns $J$};

  \node[ml] (srdp)  at (8.0,-1.8) {Stabilized RDP\\anchored at $\hat{\boldsymbol{\pi}}'$\\(adaptive $\epsilon$)};
  \node[block] (price) at (8.0,-4.0) {Pricing problem};
  \node[terminal] (stop) at (12.0,-4.0) {Optimal};

  \draw[flow] (feat) -- (ml);
  \draw[flow] (ml) -- node[lbl, above] {$\hat{\boldsymbol{\pi}}$} (proj);
  \draw[flow] (proj) -- node[lbl, above] {$\hat{\boldsymbol{\pi}}'$} (srdp);
  \draw[flow] ([xshift=-6mm]srdp.south) -- node[lbl, left] {$\boldsymbol{\pi}^{\epsilon}$} ([xshift=-6mm]price.north);
  \draw[flow] ([xshift=6mm]price.north) -- node[lbl, right] {new column} ([xshift=6mm]srdp.south);
  \draw[flow] (price.west) -| node[lbl, below, pos=0.25] {updated $J$} (proj.south);
  \draw[flow] (price) -- node[lbl, above] {converged} (stop);

  \begin{scope}[on background layer]
    \node[group, fit=(feat)(ml)] (g1) {};
    \node[group, fit=(proj)] (g2) {};
    \node[group, fit=(srdp)(price)] (g3) {};
  \end{scope}
  \node[anchor=south, font=\footnotesize\bfseries] at (g1.north) {Prediction};
  \node[anchor=south, font=\footnotesize\bfseries] at (g2.north) {Refinement};
  \node[anchor=south, font=\footnotesize\bfseries, align=center] at (g3.north) {Stabilized CG};
\end{tikzpicture}
\caption{Overview of our proposed RCG approach. An ML model predicts the optimal dual solution $\hat{\boldsymbol{\pi}}$ from instance features. Refinement projects $\hat{\boldsymbol{\pi}}$ onto the dual feasible region of the current set $J$, yielding a valid reference point $\hat{\boldsymbol{\pi}}'$. Stabilized CG then solves the relaxed dual problem~(RDP) penalized towards $\hat{\boldsymbol{\pi}}'$, with an adaptive stabilization strength $\epsilon$, and passes the resulting duals $\boldsymbol{\pi}^{\epsilon}$ to pricing. Each new column updates $J$ and potentially triggers another refinement, until no improving column remains.}
\label{fig:architecture}
\end{figure}
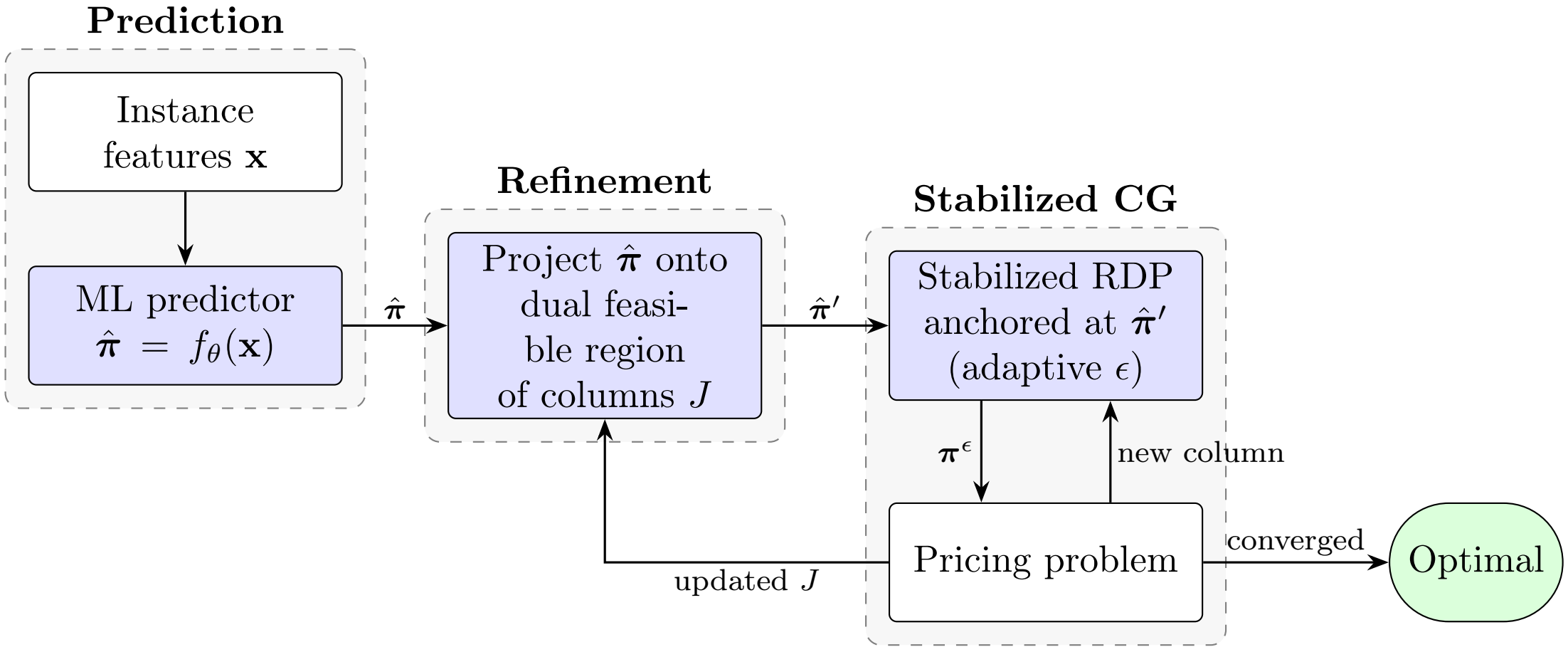

The proposed RCG method combines ML-based predictions with a refinement mechanism and an adaptive stabilization strategy to speed up the convergence of CG. Its overall architecture is illustrated in Figure~\ref{fig:architecture} with three main stages. First, an ML model predicts an initial dual solution $\boldsymbol{\hat{\pi}}$ based on instance features (\S\ref{sec:ml}). Second, if $\boldsymbol{\hat{\pi}}$ becomes infeasible as the set of generated columns $J$ expands (introducing new dual constraints), a refinement procedure projects $\boldsymbol{\hat{\pi}}$ onto the feasible dual region associated with the current column set to obtain $\boldsymbol{\hat{\pi}}'$. This guarantees that the reference point remains valid for the relaxed dual problem (\S\ref{sec:refine}). Finally, the refined dual prediction is used to stabilize the relaxed dual problem. In this stage, the stabilization parameter $\epsilon$ is adaptively tuned according to the reduced cost $\lambda^*$ to ensure smooth convergence and exact optimality (\S\ref{sec:scg}).

\subsection{Dual Solution Prediction}\label{sec:ml}

We formulate the prediction of optimal dual solutions as a regression task, where instance-specific features are mapped to their corresponding optimal dual values. Let $\{(\mathbf{x}_i^k, \pi_i^k) \mid i \in \mathcal{V}^{(k)}\}$ denote the training data for a solved instance $k \in \mathcal{K}$, where $\mathbf{x}_i^k$ represents the feature vector for dual variable $i$ in instance $k$, and $\pi_i^k$ is its associated optimal value, taken as the dual solution at the final CG iteration. Let $\hat{\pi}_i^k = f_{\theta}(\mathbf{x}_i^k)$ be the predicted dual value for variable $i$ of instance $k$ obtained from a regressor parameterized by $\theta$. The regressor is trained by minimizing the mean squared error~(MSE) across all training instances
\begin{equation}
\label{eq:reg}
    \mathcal{L}(\theta) = \frac{1}{\sum_{k \in \mathcal{K}} |\mathcal{V}^{(k)}|} \sum_{k \in \mathcal{K}} \sum_{i \in \mathcal{V}^{(k)}} \left( \pi_i^k - \hat{\pi}_i^k \right)^{2},
\end{equation}
where $\mathcal{K}$ is the set of problem instances and $|\mathcal{V}^{(k)}|$ is the number of dual variables in instance $k$.

\paragraph{Fully Connected Neural Network (FCNN)} We first employ an FCNN, also known as a multilayer perceptron, to model the relationship between features and optimal dual solutions. An FCNN consists of a sequence of fully connected layers, each applying a learned linear transformation followed by a nonlinear activation. Stacking such layers allows the network to approximate complex nonlinear mappings, in our case from the feature vector of a dual variable to its optimal value. The input layer incorporates problem-specific and statistical features (see \S\ref{sec:application}). For each hidden layer $\ell \in \{1, \dots, L\}$, the transformation is defined as:
\begin{equation}
    \mathbf{h}^{(\ell+1)} = \sigma(\mathbf{W}^{(\ell)}\mathbf{h}^{(\ell)} + \mathbf{b}^{(\ell)}),
\end{equation}
where $\mathbf{h}^{(\ell)}$ represents the hidden feature vector, $\mathbf{W}^{(\ell)}$ and $\mathbf{b}^{(\ell)}$ are the weight matrix and bias vector, respectively, and $\sigma(\cdot)$ denotes the Rectified Linear Unit ($\mathrm{ReLU}$) activation function. 
Finally, a linear output layer maps the last hidden state $\mathbf{h}^{(L+1)}$ to the predicted dual solution.

\paragraph{Graph Neural Networks} 
As many COPs can be naturally represented as graphs, GNNs offer a powerful alternative by learning latent features directly from the problem structure rather than relying heavily on hand-crafted features. In a GNN, each node carries an embedding that is updated layer by layer by aggregating the embeddings of its neighbors~(message passing), so that after $L$ layers it summarizes the node's $L$-hop neighborhood. Since the same parameters are shared across all nodes, a trained GNN can be applied to graphs of any size. For problems on unweighted graphs, such as graph coloring, we employ Graph Convolutional Networks (GCNs) \citep{kipf2016gcn} implemented via PyG \citep{fey2019fast}. For each layer $\ell \in \{1, \dots, L\}$, the propagation rule is defined as:
\begin{equation}
    \mathbf{H}^{(\ell+1)} = \sigma \left( \tilde{\mathbf{D}}^{-\frac{1}{2}} \tilde{\mathbf{A}} \tilde{\mathbf{D}}^{-\frac{1}{2}} \mathbf{H}^{(\ell)} \mathbf{W}^{(\ell)} \right),
\end{equation}
where $\tilde{\mathbf{A}} = \mathbf{A} + \mathbf{I}$ is the adjacency matrix with self-loops, $\mathbf{H}^{(\ell)}$ is the matrix of hidden node features (embeddings), $\tilde{\mathbf{D}}$ is the diagonal degree matrix with entries $\tilde{D}_{ii} = \sum_{j} \tilde{A}_{ij}$, $\mathbf{W}^{(\ell)}$ denotes the layer-specific trainable weight matrix, and $\sigma(\cdot)$ is the ReLU activation function.

For problems with non-uniform edge weights, such as vehicle routing, we adopt a Message-Passing Neural Network (MPNN) framework \citep{gilmer2017neural} enhanced by a distance-based attention mechanism. For each layer $\ell \in \{1, \dots, L\}$, the model iteratively updates node and edge embeddings to capture structural and spatial dependencies. In the message generation phase, each neighbor $j \in \mathcal{N}(i)$ of node $i$, where $\mathcal{N}(i)$ denotes the set of nodes adjacent to $i$, transmits a message $\mathbf{m}_{ji}^{(\ell)}$ to node $i$, modulated by a fixed attention factor $\alpha_{ji}$. Specifically, the message is computed as
\begin{equation}
    \mathbf{m}_{ji}^{(\ell)} = \alpha_{ji} \cdot \mathsf{MLP}_{\text{msg}} \left( \mathbf{h}_i^{(\ell)}, \mathbf{h}_j^{(\ell)}, \mathbf{e}_{ji}^{(\ell)} \right),
\end{equation}
where $\mathbf{h}_i^{(\ell)}$ and $\mathbf{h}_j^{(\ell)}$ denote the hidden features of nodes $i$ and $j$ at layer $\ell$, and $\mathbf{e}_{ji}^{(\ell)}$ represents the features of the edge connecting them. The factor $\alpha_{ji}$ is the inverse of the edge weight (e.g., distance), and $\mathsf{MLP}_{\text{msg}}(\cdot)$ is a multilayer perceptron that learns to extract relevant relational features from these inputs.
This weighting $\alpha_{ji}$ ensures that proximal nodes have a stronger influence during feature aggregation. Subsequently, each node $i$ updates its hidden features by aggregating the incoming messages from its neighborhood
\begin{equation}
    \mathbf{h}_i^{(\ell+1)} = \mathsf{MLP}_{\text{node}} \left( \mathbf{h}_i^{(\ell)}, \, \sum_{j \in \mathcal{N}(i)} \mathbf{m}_{ji}^{(\ell)} \right).
\end{equation}
This step allows the model to refine node embeddings by combining their previous state with the summarized neighborhood information. To facilitate bidirectional information flow and ensure that edge features evolve alongside node embeddings, the edge embeddings are also refined
\begin{equation}
    \mathbf{e}_{ji}^{(\ell+1)} = \mathsf{MLP}_{\text{edge}} \left( \mathbf{e}_{ji}^{(\ell)}, \mathbf{h}_j^{(\ell)}, \mathbf{h}_i^{(\ell)} \right).
\end{equation}

After $L$ layers of message passing, MPNN employs a final linear regression layer to map the terminal node embeddings $\mathbf{h}_i^{(L+1)}$ to the predicted dual solution $\hat{\pi}_i$.

\subsection{Refining ML-Predicted Dual Solutions}\label{sec:refine}

Consider the dual formulation of the RMP of \eqref{eq:cg}, denoted as the relaxed dual problem~(RDP)
{
\begin{subequations}\label{eq:dual-cg}
\begin{align}
    (\text{RDP}): \quad \max_{\boldsymbol{\pi}} \quad & \sum_{i \in \mathcal{V}} b_i \pi_i \\
    \text{s.t.} \quad & \sum_{i \in \mathcal{V}} a_{ij} \pi_i \leq c_j, & \forall j \in J, \label{eq:dualcons} \\ 
    & \pi_i \geq 0, & \forall i \in \mathcal{V}.           
\end{align}
\end{subequations}
}
Here, $J \subseteq \mathcal{J}$ represents the subset of columns currently included in the RMP; each column $j \in J$ in the RMP corresponds to a dual constraint in the RDP. We denote the feasible region of the RDP by the polyhedron
\begin{equation}\label{eq:dualpoly}
    \Pi(J) = \big\{ \boldsymbol{\pi} \in \mathbb{R}^{|\mathcal{V}|}_{+} \;\big|\; \mathbf{a}_j^\top \boldsymbol{\pi} \leq c_j,\ \forall j \in J \big\},
\end{equation}
where $\mathbf{a}_j = (a_{ij})_{i \in \mathcal{V}}$ is the coefficient vector of column $j$.

As new columns are generated throughout the CG process, additional constraints are imposed on the RDP, shrinking the dual feasible space. Consequently, an ML-predicted dual solution $\boldsymbol{\hat{\pi}}$ that was feasible in earlier iterations may eventually violate a newly added constraint in \eqref{eq:dualcons}, making it infeasible. When such an infeasible prediction is used as a reference point for stabilization, the resulting ``basin-of-attraction'' effect may pull the dual variables towards an infeasible region, misguiding the search and potentially leading to slow convergence.

To address this, we propose a mechanism to refine infeasible predictions. Specifically, when the predicted dual solution $\boldsymbol{\hat{\pi}}$ becomes infeasible, we solve a quadratic programming (QP) problem to identify the closest feasible dual vector $\boldsymbol{\hat{\pi}}'$
{
\begin{subequations}\label{eq:quadratic}
\begin{align}
    \min_{\boldsymbol{\hat{\pi}}'} \quad & \sum_{i \in \mathcal{V}} (\hat{\pi}'_i - \hat{\pi}_i)^2 \\
    \text{s.t.} \quad & \sum_{i \in \mathcal{V}} a_{ij} \hat{\pi}'_i \leq c_j, & \forall j \in J, \label{eq:dualspace} \\
    & \hat{\pi}'_i \geq 0, & \forall i \in \mathcal{V}.
\end{align}
\end{subequations}
}
The refined dual solution $\boldsymbol{\hat{\pi}}'$ is the point in the current dual feasible region that minimizes the Euclidean distance to the predicted dual solution $\boldsymbol{\hat{\pi}}$. Geometrically, this corresponds to the Euclidean projection of $\boldsymbol{\hat{\pi}}$ onto the dual feasible region. The refined solution $\boldsymbol{\hat{\pi}}'$ ensures that the stabilization process remains guided by a valid reference point in subsequent iterations.

The QP~\eqref{eq:quadratic} needs to be solved in full only at initialization, when the ML prediction may violate several of the initial constraints. Thereafter, the reference point is replaced by its refinement, $\boldsymbol{\hat{\pi}} \leftarrow \boldsymbol{\hat{\pi}}'$, so it remains feasible for every constraint in the current RDP. Let $\tilde{J}$ denote the set of columns before the current iteration and $j^* \notin \tilde{J}$ the newly generated column, so that $J = \tilde{J} \cup \{j^*\}$. Since $\boldsymbol{\hat{\pi}} \in \Pi(\tilde{J})$, only the constraint of column $j^*$ can be violated. Furthermore, because all columns are nonnegative, lowering dual values cannot violate any existing constraint, so the projection only needs to account for the new constraint and nonnegativity. The following theorem shows that the QP then reduces to finding the root of a continuous, piecewise-linear function of a single scalar.

\begin{theorem}\label{theorem:analytic}
Let $\boldsymbol{\hat{\pi}} \in \Pi(\tilde{J})$ violate the new constraint, i.e., $\mathbf{a}_{j^*}^\top \boldsymbol{\hat{\pi}} > c_{j^*}$. Then the unique solution of the QP \eqref{eq:quadratic} is
\begin{equation}\label{eq:waterfill}
    \boldsymbol{\hat{\pi}}' = \max\big( \boldsymbol{\hat{\pi}} - \mu^* \mathbf{a}_{j^*},\ \mathbf{0} \big),
\end{equation}
where the maximum is taken component-wise and $\mu^* > 0$ is a root of the continuous, piecewise-linear and nonincreasing function
\begin{equation}\label{eq:phi}
    \varphi(\mu) = \sum_{i \in \mathcal{V}} a_{ij^*} \max\big(\hat{\pi}_i - \mu\, a_{ij^*},\ 0\big) - c_{j^*}, \qquad \mu \geq 0.
\end{equation}
Moreover, the new constraint is active at the refined point, $\mathbf{a}_{j^*}^\top \boldsymbol{\hat{\pi}}' = c_{j^*}$.
\end{theorem}

Theorem~\ref{theorem:analytic} provides a general projection mechanism that considers only the newly introduced constraint, with the refined point obtained by projecting the reference point onto this constraint while maintaining nonnegativity. (See~\ref{appendix-proofs} for all proofs.) The refinement can be reduced to determining the scalar parameter $\mu^*$, without solving the original QP. Because $\varphi$ is piecewise linear, $\mu^*$ can be computed exactly, without iterative root-finding. We adapt a sorting-based projection approach~\citep{duchi2008efficient} to handle the column-dependent coefficients $a_{ij^*}$.

\paragraph{Computing $\mu^*$} Let $\mathcal{V}_{j^*} = \{ i \in \mathcal{V} \mid a_{ij^*} > 0 \}$ denote the set of rows covered by column $j^*$. The breakpoints of $\varphi$ are the ratios $r_i = \hat{\pi}_i / a_{ij^*}$ for $i \in \mathcal{V}_{j^*}$. We first sort these breakpoints in increasing order. Between two consecutive breakpoints, the active set $A = \{ i \in \mathcal{V}_{j^*} \mid r_i > \mu \}$ remains unchanged, and $\varphi(\mu)$ reduces to a linear function
\[
    \varphi(\mu) = \sum_{i \in A} a_{ij^*} \hat{\pi}_i - \mu \sum_{i \in A} a_{ij^*}^2 - c_{j^*}.
\]
Hence, the root within a given interval can be calculated directly as
\[
    \mu = \frac{\sum_{i \in A} a_{ij^*} \hat{\pi}_i - c_{j^*}}{\sum_{i \in A} a_{ij^*}^2}.
\]
To identify the interval containing $\mu^*$, we traverse the sorted breakpoints in increasing order, starting with all indices in the active set. At each breakpoint, we remove all indices whose breakpoints have been reached and update the two sums accordingly. We then calculate the candidate root for the next interval and check whether it lies within that interval. Once it does, we have obtained $\mu^*$ exactly. Since each update and interval check requires constant time, the overall complexity is $\mathcal{O}(|\mathcal{V}_{j^*}|\log|\mathcal{V}_{j^*}|)$, dominated by sorting.

As a special case, let
\begin{equation}\label{eq:analytic}
    t = \frac{\mathbf{a}_{j^*}^\top \boldsymbol{\hat{\pi}} - c_{j^*}}{\|\mathbf{a}_{j^*}\|_2^2}.
\end{equation}
If the projection of $\boldsymbol{\hat{\pi}}$ onto the hyperplane $\mathbf{a}_{j^*}^\top \boldsymbol{\pi} = c_{j^*}$ is nonnegative, then $\mu^* = t$, and the solution of Eq.~\eqref{eq:quadratic} reduces to this hyperplane projection,
\[
    \boldsymbol{\hat{\pi}}' = \boldsymbol{\hat{\pi}} - t\, \mathbf{a}_{j^*}.
\]

\subsection{CG Stabilization with Adaptive Penalization}\label{sec:scg}

To stabilize the CG process, we adopt a stabilized relaxed dual problem (S-RDP) formulation that penalizes deviations of the dual solution $\boldsymbol{\pi}$ from a reference point~\citep{DuSCG,kraul2023scg}. We utilize the ML-based prediction $\boldsymbol{\hat{\pi}}$ (refined if necessary, as described in \S\ref{sec:refine}) as this reference point. The S-RDP is formulated as follows:
{
\setlength{\abovedisplayskip}{0pt}
\setlength{\belowdisplayskip}{0pt}
\begin{subequations}\label{eq:scg}
\begin{align}
    (\text{S-RDP}): \max_{\boldsymbol{\pi}, \mathbf{w}^{-}, \mathbf{w}^{+}} \quad & \sum_{i \in \mathcal{V}} (b_i \pi_i - \epsilon w_i^{-} - \epsilon w_i^{+}) \label{eq:scgdualobj}\\
    \text{s.t.} \quad & \sum_{i \in \mathcal{V}} a_{ij} \pi_i \leq c_j, & \forall j \in J \label{eq:dualcut}\\
    & \pi_{i} + w_i^{-} \geq \hat{\pi}_{i}, & \forall i \in \mathcal{V} \label{eq:dualmdp-3}\\
    & \pi_{i} - w_i^{+} \leq \hat{\pi}_{i}, & \forall i \in \mathcal{V} \label{eq:dualmdp-4}\\
    & \pi_i, w_{i}^{-}, w_{i}^{+} \geq 0, & \forall i \in \mathcal{V}. 
\end{align}
\end{subequations}
}
The slack variables $w_i^{-}$ and $w_i^{+}$ measure the extent to which the current dual solution $\pi_i$ falls below or exceeds the predicted value $\hat{\pi}_i$, respectively. These deviations are penalized in the objective function with a parameter $\epsilon \ge 0$, which controls the strength of stabilization. When $\epsilon = 0$, the S-RDP reduces to the standard RDP defined in Eq.~\eqref{eq:dual-cg}. Conversely, increasing $\epsilon$ imposes a stronger ``basin-of-attraction,'' pulling the dual variables $\boldsymbol{\pi}$ toward the predicted values $\boldsymbol{\hat{\pi}}$. 

The penalty parameter $\epsilon$ fundamentally changes the dual problem in the sense that the minimum reduced cost calculated with the stabilized solution $\boldsymbol{\pi}^{\epsilon}$ is no longer guaranteed to be nonpositive~\citep{shenadaptive}. Intuitively, if $\boldsymbol{\hat{\pi}}$ is an interior point and $\epsilon$ is large, $\boldsymbol{\pi}^{\epsilon}$ is pulled into the interior of the dual polyhedron. In such cases, no dual constraints can be generated to cut off $\boldsymbol{\pi}^{\epsilon}$, leading to a positive minimum reduced cost. Therefore, once the S-RDP fails to yield a column with negative reduced cost, it is necessary to solve the RDP (by setting $\epsilon=0$) to prove optimality.

The magnitude of $\epsilon$ plays an important role in the efficacy of the algorithm. In the early stages of the CG process, when dual solutions from the RDP are of low quality, a larger penalty is beneficial to guide the search towards a high-quality ML prediction. However, as the algorithm converges and the current dual solution potentially becomes more accurate than the ML prediction, the penalty should be reduced. Consequently, dynamically adjusting $\epsilon$ based on the progress of CG is essential. 

To this end, we propose an adaptive strategy that updates $\epsilon$ based on the minimum reduced cost $\lambda^*$ obtained in each CG iteration. Let $\boldsymbol{\pi}^{\epsilon}$ denote the optimal solution to the S-RDP and $\lambda^* = \min_{j \in \mathcal{J}} \{c_j - \sum_{i \in \mathcal{V}} \pi^{\epsilon}_i a_{ij}\}$ be the minimum reduced cost over the set of all possible columns $\mathcal{J}$. The adaptive penalty parameter is computed as
\begin{equation}
\label{eq:epsilon}
    \epsilon = 
    \begin{cases}
        \frac{\lambda^*}{\lambda^* - c_{j^*}}, & \text{if } \lambda^* < 0, \\
        0, & \text{if } \lambda^* \geq 0,
    \end{cases}
\end{equation}
where $j^*$ is the column achieving the minimum reduced cost and $c_{j^*}$ is its corresponding cost coefficient. This ensures that when $\lambda^* \ll 0$ (indicating substantial potential for objective improvement), $\epsilon$ remains large. As $\lambda^*$ approaches $0$, $\epsilon$ naturally decays, facilitating a smooth transition from the S-RDP to the standard RDP to guarantee convergence. This rule generalizes the strategy in \citet{shenadaptive} (where $c_j \equiv 1$) to COPs with non-uniform column costs. Importantly, this extension is non-trivial and relies on a different theoretical foundation, as detailed below.

We characterize the theoretical properties of the adaptive stabilization parameter $\epsilon$ and establish that its magnitude is rigorously governed by the progress of CG. This result is established based on a lower bound on the objective value of the master problem \eqref{eq:cg}, as introduced by \citet{farley1990note}.
\begin{lemma}\label{lemma:farley} \citep{farley1990note}
    Given a dual solution $\boldsymbol{\pi}$, a valid lower bound $L(\boldsymbol{\pi})$ on the optimal objective value of the master problem is given by:
    \begin{equation}
        L(\boldsymbol{\pi}) = z(\boldsymbol{\pi}) \min_{j \in \mathcal{J}} \left\{ \frac{c_j}{\sum_{i \in \mathcal{V}} a_{ij} \pi_i} \right\},
    \end{equation}
    where $z(\boldsymbol{\pi}) = \sum_{i \in \mathcal{V}} b_i \pi_i$ is the objective value of the dual solution $\boldsymbol{\pi}$.
\end{lemma}

Based on the dual solution $\boldsymbol{\pi}^{\epsilon}$ obtained from the S-RDP, we can compute a valid lower bound $L(\boldsymbol{\pi}^{\epsilon})$ for the master problem. Conversely, let $\boldsymbol{\pi}^*$ be the optimal solution to the standard RDP; its objective value $z(\boldsymbol{\pi}^*) = \sum_{i \in \mathcal{V}} b_i \pi^*_i$ is a valid upper bound for the master problem. Consequently, the ratio $g = 1 - L(\boldsymbol{\pi}^{\epsilon})/z(\boldsymbol{\pi}^*)$ defines a relative optimality gap, which measures the progress of the master problem being solved to optimality. Theorem~\ref{theorem:penalty} establishes that the adaptive penalty parameter $\epsilon$ is upper-bounded by this relative gap. This ensures that as the algorithm converges toward optimality, the stabilization strength naturally decays to zero.
\begin{theorem}\label{theorem:penalty} 
    Let $\boldsymbol{\pi}^{\epsilon}$ and $\boldsymbol{\pi}^*$ be the optimal solutions to the S-RDP and the standard RDP, respectively. The adaptive penalty parameter $\epsilon$, defined in Eq.~\eqref{eq:epsilon}, satisfies:
    \begin{equation}\label{eq:bound}
        0 \leq \epsilon \leq g,
    \end{equation}
    where $g = 1 - L(\boldsymbol{\pi}^{\epsilon})/z(\boldsymbol{\pi}^*)$ is the relative optimality gap. 
\end{theorem}

In practice, solving the pricing subproblem to optimality in every iteration of CG is not strictly required, as any column with a negative reduced cost may improve the RMP objective. Consequently, heuristic methods are frequently employed to generate improving columns quickly when the exact pricing problem is computationally expensive. Crucially, we demonstrate that the theoretical guarantee for the adaptive penalty parameter $\epsilon$ remains valid under heuristic pricing.
\begin{corollary}\label{corollary}
    Let $j^h \in \mathcal{J}$ be a column identified by a heuristic pricing method with reduced cost $\lambda^h$ and cost coefficient $c_{j^h}$. The penalty parameter $\epsilon$ derived from this column according to Eq.~\eqref{eq:epsilon} satisfies $0 \leq \epsilon \leq g$, where $g$ is the relative optimality gap. 
\end{corollary}
The complete procedure is summarized in Algorithm~\ref{alg:refinescg} in~\ref{appendix-pseudocode}.

\section{Application to Classic Problems}
\label{sec:application}

In this section, we show the broad applicability of our RCG method to three classic NP-hard COPs: graph coloring, bin packing, and capacitated vehicle routing.

\subsection{Graph Coloring Problem}
Consider a graph~$G(\mathcal{V}, \mathcal{E})$, where $\mathcal{V}$ denotes the set of vertices and $\mathcal{E}$ the set of edges. The graph coloring problem (GCP) seeks to minimize the number of colors assigned to the vertices such that no two adjacent vertices share the same color. In the context of CG, the RMP is formulated as a set covering problem, while the pricing subproblem corresponds to a maximum weight independent set problem, with vertex weights determined by the current dual solution of the RMP (detailed formulations are provided in~\ref{appendix:gcp}). Here, our focus is on the development of ML models to predict the optimal dual value for each vertex in a given GCP instance.

\paragraph{FCNN-based Dual Prediction} 
The performance of the FCNN model depends heavily on the design of the input features. To characterize each vertex $i \in \mathcal{V}$ (representing a dual variable) for the GCP, we extract a combination of graph features and statistical measures derived from a pool of sampled feasible columns. The graph features include the vertex degree $d_i = |\mathcal{N}(i)|$, which captures local connectivity, and the graph density $\rho = 2|\mathcal{E}| / (|\mathcal{V}|(|\mathcal{V}| - 1))$, which reflects global topology. To derive statistical features, we generate a set of columns $S$ consisting of maximal independent sets (MISs) using the random sampling method proposed in \citet{usingstatistical}. The first statistical feature is the occurrence frequency of vertex $i$ in the samples, computed as $|S_i|/|S|$, where $S_i \subseteq S$ is the subset of MISs that contain vertex $i$. Intuitively, a high frequency suggests that the vertex is easily covered by the MISs, which often correlates with a smaller optimal dual value. The second set of statistical features captures the cardinality characteristics of the MISs containing vertex $i$. We use the maximum, minimum, and mean cardinality:
\begin{equation}
    \max_{s \in S_i} |s|, \quad \min_{s \in S_i} |s|, \quad \text{and} \quad \frac{1}{|S_i|} \sum_{s \in S_i} |s|,
\end{equation}
where $|s|$ denotes the number of vertices in MIS $s$. The third set of statistical features is based on the average degree of vertices within an MIS $s \in S$, defined as $\overline{d}(s) = \sum_{v \in s} d_v/|s|$. We calculate the maximum, minimum, and mean of these average degrees across the sampled sets in $S_i$:
\begin{equation}
    \max_{s \in S_i} \overline{d}(s), \quad \min_{s \in S_i} \overline{d}(s), \quad \text{and} \quad \frac{1}{|S_i|} \sum_{s \in S_i} \overline{d}(s). 
\end{equation}
These features provide the ML model with signals regarding the relationship between a vertex and its potential neighbors in a color class.

\paragraph{GNN-based Dual Prediction}
The GCP is inherently defined on an undirected graph $G(\mathcal{V}, \mathcal{E})$, where the vertices directly correspond to the dual variables. Given the absence of edge weights in this problem, we employ the GCN architecture described in \S\ref{sec:ml} to predict the dual solutions. We initialize the vertex features uniformly, allowing the model to automatically learn latent representations for each vertex through node propagation based on the graph structure.

\subsection{Bin Packing Problem}

Given a set of items $\mathcal{V}$, where each item $i \in \mathcal{V}$ has a nonnegative weight $w_i$, and a supply of bins with uniform capacity $W$, the bin packing problem (BPP) aims to assign all items to a minimum number of bins without exceeding the capacity of any bin. In the CG context, the RMP is typically expressed as a set covering formulation, while the pricing subproblem is a one-dimensional knapsack problem~(see~\ref{appendix:bpp} for the detailed formulations). Below, we describe the ML models developed to predict the optimal dual variables for the BPP.

\paragraph{FCNN-based Dual Prediction}
To train the FCNN model, we design a set of problem-specific and statistical features to characterize each dual variable, which corresponds to an item in the BPP. For the problem-specific feature, we calculate the normalized weight of each item $i \in \mathcal{V}$, defined by the weight-to-capacity ratio $w_i/W$. Statistical features are derived based on a collection of packing patterns $\mathcal{P}$ generated via random sampling. Let $\mathcal{P}_i = \{p \in \mathcal{P} \mid i \in p\}$ denote the subset of sampled patterns that include item $i$. The first statistical feature is the occurrence frequency of item $i$, defined as $|\mathcal{P}_i|/|\mathcal{P}|$. A high frequency shows that the item is easily accommodated across a wide range of feasible patterns, indicating that it is likely to have a smaller optimal dual value. In addition, we calculate statistical features related to the cardinality characteristics of the patterns containing item $i$. We use the maximum, minimum, and mean cardinality of the patterns in $\mathcal{P}_i$:
\begin{equation}
    \max_{p \in \mathcal{P}_i} |p|, \quad \min_{p \in \mathcal{P}_i} |p|, \quad \text{and} \quad \frac{1}{|\mathcal{P}_i|} \sum_{p \in \mathcal{P}_i} |p|,
\end{equation}
where $|p|$ denotes the number of items included in pattern $p$. These features provide the ML model with information about how many other items the item $i$ typically shares a bin with.

\paragraph{GNN-based Dual Prediction}
To employ a GNN for the BPP, we model each problem instance as a complete undirected graph $G(\mathcal{V}, \mathcal{E})$, where each vertex corresponds to an item and all vertex pairs are connected. The initial vertex features consist of the normalized weight $w_i/W$ for each item $i \in \mathcal{V}$, with the remaining feature dimensions initialized uniformly. We apply the GCN model (see \S\ref{sec:ml}) over this complete graph to capture the global interactions between items and predict the optimal dual value for each item (dual variable).

\subsection{Capacitated Vehicle Routing Problem}

Consider a fleet of vehicles with a uniform capacity $Q$, a depot denoted by node $0$, and a set of customers $\mathcal{V} = \{1, \dots, n\}$, where each customer $i \in \mathcal{V}$ has a nonnegative demand $q_i$. Let $c_{ij}$ represent the travel distance between nodes $i, j \in \mathcal{V} \cup \{0\}$. The capacitated vehicle routing problem (CVRP) aims to minimize the total distance required to serve all customers, such that each vehicle starts and ends at the depot without exceeding its capacity. In the CG framework, we formulate the RMP as a set covering problem and the pricing subproblem as a resource-constrained elementary shortest path problem; detailed formulations are provided in~\ref{appendix:cvrp}. 

To implement the RCG method for the CVRP, we train ML models to predict the optimal dual values associated with each customer $i \in \mathcal{V}$. Unlike the GCP and BPP, where unit column costs bound the dual variables within $[0,1]$, dual variables in the CVRP are scale-dependent and determined by the magnitude of the travel distances in a problem instance. To improve the generalizability of our ML models across instances with varying distance scales, we normalize the optimal dual values by the maximum edge distance $c_{\max}$ of each instance and rescale the model predictions during inference to recover the original cost domain.

\paragraph{FCNN-based Dual Prediction}
For the training of FCNN, we design problem-specific and statistical features to characterize customers in a problem instance. We use the demand-to-capacity ratio, $q_i/Q$, to describe the demand features of each customer $i$, and the distance to the depot to capture its accessibility. Additionally, we incorporate distance-based neighborhood features, which consist of the distance to the nearest neighbor and the average distance to $k$ nearest neighbors, as well as angular-based neighborhood features measuring the minimum and average angular differences to the $k$ nearest neighbors relative to the depot. These features aim to capture spatial clustering patterns around each customer. We derive statistical features from randomly sampled feasible routes, denoted by $\mathcal{R}$. The first statistical feature is the occurrence frequency of customer $i$, defined as $|\mathcal{R}_i|/|\mathcal{R}|$, where $\mathcal{R}_i = \{r \in \mathcal{R} \mid i \in r\}$ represents the subset of sampled routes that serve customer $i$. The second group of features captures the cardinality characteristics of the routes containing customer $i$, specifically the maximum, minimum, and mean number of customers per route:
\begin{equation}
    \max_{r \in \mathcal{R}_i} |r|, \quad \min_{r \in \mathcal{R}_i} |r|, \quad \text{and} \quad \frac{1}{|\mathcal{R}_i|} \sum_{r \in \mathcal{R}_i} |r|,
\end{equation}
where $|r|$ denotes the number of customers in route $r$. These features quantify whether the customer $i$ typically appears in large routes or is served on smaller ones. 

\paragraph{GNN-based Dual Prediction}

To train the GNN model, we represent each CVRP instance as a complete undirected graph $G(V, E)$, where $V = \mathcal{V} \cup \{0\}$ is the set of nodes comprising the customers $\mathcal{V}$ and the depot $\{0\}$. Given that edge weights (distances) are fundamental to the structure of the problem, we employ the MPNN architecture described in \S\ref{sec:ml} to predict the dual solutions. Node features are initialized with the demand-to-capacity ratio $q_i/Q$ for each $i \in \mathcal{V}$ (with $q_0 = 0$ for the depot), while edge features are initialized with the corresponding travel distances $c_{ij}$. 

\section{Computational Results}\label{sec:exp}

\subsection{Experimental Setup}
\paragraph{Dataset} For the GCP, we use instances from Matilda~\citep{smith2014towards} to train our ML models and Graph Coloring Benchmarks~(GCB)~\citep{gcb_website} as our test instances. The GCB comprises various graph classes with diverse topological characteristics; we evaluate our models on representative classes including `DSJC' (4 graphs), `FullIns' (6 graphs), `Insertions' (5 graphs), `myciel' (4 graphs), and `queen' (9 graphs), which span a wide range of sizes and densities. For the BPP, we use the instances with $60$ and $120$ items from the Falkenauer dataset~\citep{falkenauer1996hybrid} for training and benchmark instances from~\citet{delorme2016bin} for testing. We only include instances with $200$, $300$, and $400$ items, resulting in a total of $144$ test instances. Finally, for the CVRP, the training data consist of the 10 instances from Set A of CVRPLIB~\citep{cvrplib_1995} with fewer than $40$ customers. The testing data consist of $28$ instances with fewer than $60$ customers, including the remaining $9$ from Set A and $19$ from Set P. This allows us to assess the performance of our models on unseen and mostly larger problem instances.

\paragraph{Implementation Details of ML Models} We employ a uniform architecture for the FCNNs across all three COPs, consisting of three hidden layers ($L=3$) with a hidden dimension of 32. The GNNs comprise three layers with a hidden dimension of 16. Statistical features are computed from $10|\mathcal{V}|$ columns sampled per instance using Algorithm~\ref{alg:statsample} in~\ref{appendix-pseudocode}, and the CVRP neighborhood features use $k = 5$. Both ML models are trained to minimize the MSE between the predicted and optimal dual values. We use the Adam optimizer~\citep{kingma2014adam} with a learning rate of $0.001$ and train the ML models for up to 1000 epochs. To prevent overfitting, the training data is randomly partitioned into an $80\%$ training set and a $20\%$ validation set, and training incorporates early stopping, halting the process if the validation loss does not improve over 20 consecutive epochs. Our data and code are available at the GitHub repository~\url{https://github.com/hongjie-ml/RCG}. 

\paragraph{Implementation Details of CG} 
To initialize the CG process, we randomly generate $|\mathcal{V}|$ feasible columns to ensure the initial primal feasibility of the RMP. We utilize Gurobi \citep{gurobi} to solve the RMP, while the pricing subproblems are addressed using specialized solvers. For the BPP, the knapsack subproblem is solved exactly via dynamic programming. For the GCP and CVRP, we adopt a hybrid pricing strategy: a heuristic is invoked first, and an exact solver is only applied if the heuristic fails to identify an improving column. Specifically, for the GCP, we use the state-of-the-art LSCC heuristic \citep{wang2016two} with Gurobi as the exact solver. For the CVRP, the shortest path subproblem is solved using a heuristic labeling method combined with a bidirectional exact labeling algorithm \citep{righini2006symmetry}. To isolate the impact of the stabilization framework and ensure consistency with previous studies \citep{kraul2023scg, shenadaptive}, only one column (with the most negative reduced cost found) is added to the RMP at each iteration. We impose a time limit of $1{,}800$ seconds per instance. All reported solution times account for the entire computational process, with feature extraction and ML inference overhead incorporated for ML-based methods. To alleviate randomness (which influences the initial column set, the extracted features for ML prediction, and heuristic pricing behavior), each method is evaluated across 10 random seeds (ranging from 1 to 10). Performance is measured by the number of CG iterations to optimality and the total wall-clock time. For each instance, results are first averaged over the 10 seeds and then summarized across instances: solution times, iteration counts, and master and subproblem times use geometric means at both levels, whereas pricer counts and refinements use arithmetic means. Unless stated otherwise, only instances solved to optimality by all compared methods on all seeds are included. Experiments are executed on a compute cluster equipped with 32-core AMD EPYC-Rome processors.

\subsection{Evaluation of ML Models}
We evaluate the prediction accuracy of the FCNN, which utilizes manually engineered features, against the GNN, which employs automated feature learning directly from the graph structure. Both models are trained on small-scale instances and evaluated on larger, structurally diverse benchmarks to assess their generalization ability. Table~\ref{tab:mse_fcnn_gcn_train_test} reports the training and testing MSE for both ML models across the three problems. For reference, we include a random baseline consisting of values sampled uniformly from the interval $[0,1]$.

The results show that both ML models achieve substantially lower training MSEs than the random baseline across all three problems, suggesting that they have successfully captured the underlying mappings for predicting dual solutions. However, the GNN models exhibit signs of overfitting, with testing MSEs substantially higher than their corresponding training MSEs. This generalization gap is most pronounced in the BPP, where the MSE increases from $0.012$ during training to $0.291$ on the test data. This performance degradation is likely attributable to the graph representation used for the BPP. Since each instance is modeled as a complete graph relying only on the weight-to-capacity ratio as a node feature, the resulting structure lacks the topological diversity required for the model to learn complex and transferable latent features. Consequently, the GNN overfits to the small-scale training instances but fails to generalize to larger unseen test instances. In contrast, the FCNN with hand-crafted features achieves robust performance across both training and testing phases. It achieves comparable or better testing accuracy compared to the GNN, highlighting its strong generalization capabilities across diverse problem types. Based on this empirical evidence, we utilize the FCNN-based predictions for all subsequent ML-guided CG stabilization experiments.

\begin{table}[!tb]
\caption{Mean Squared Error~(MSE) comparison of ML architectures across training and testing datasets. The baseline represents sampling values uniformly from $[0, 1]$.}\label{tab:mse_fcnn_gcn_train_test}
\centering
\begin{adjustbox}{max width=\textwidth}
\begin{tabular}{lcccccc}
\toprule
\multirow{2}{*}{Problem} & \multicolumn{2}{c}{Baseline} & \multicolumn{2}{c}{FCNN} & \multicolumn{2}{c}{GNN} \\
\cmidrule(lr){2-3} \cmidrule(lr){4-5} \cmidrule(lr){6-7} & Train & Test  & Train & Test & Train & Test \\
\midrule
GCP & 0.231 & 0.274 & 0.028 & 0.036 & 0.006 & 0.050 \\
BPP & 0.121 & 0.166 & 0.032 & 0.052 & 0.012 & 0.291 \\
CVRP & 0.195 & 0.182 & 0.004 & 0.025 & 0.005 & 0.020 \\
\bottomrule
\end{tabular}
\end{adjustbox}
\end{table}

\subsection{Evaluation of Refinement Mechanism}

To evaluate the efficacy of the refinement mechanism, we compare the performance of the RCG method with and without the projection-based refinement. The results are presented in Table~\ref{tab:refinement_results}, which reports the geometric means of solution time and the number of CG iterations. We use geometric means because both metrics exhibit substantial variation across instances and arithmetic means would be dominated by a few hard instances. The table shows that RCG with refinement consistently outperforms the variant without refinement across all tested problem classes. This indicates that rectifying infeasible dual reference points enhances the convergence of the CG process.  

Specifically, for the GCP, the refinement mechanism reduces the number of CG iterations by $15.8\%$, leading to a $19.8\%$ reduction in total solution time. For the CVRP, although the number of iterations is reduced by $17.6\%$, the total solution time decreases by only $12.3\%$. This discrepancy is due to the computational bottleneck of the pricing subproblem; the exact bidirectional labeling algorithm consumes the majority of the execution time, and the number of columns found by the exact pricer remains nearly identical between the two methods ($6.00$ vs. $5.79$).

For the BPP, the refinement mechanism achieves a $3.3\%$ reduction in the number of CG iterations and a $14.9\%$ reduction in the total solution time. The BPP has the highest average number of refinements ($43.77$, compared with $10.45$ for the GCP and $18.85$ for the CVRP), mainly because it requires many more CG iterations. The number of refinements corresponds to approximately $7\%$, $8\%$, and $14\%$ of the mean number of generated columns ($N_{\text{heu}} + N_{\text{ex}}$) for the GCP, BPP, and CVRP, respectively. This indicates that infeasible dual reference points are refined most frequently for the CVRP, while only a small fraction of the iterations requires refinement in all three problems.

\begin{table}[!tb]
\caption{Impact of the refinement mechanism on the performance of the RCG method. Results are averaged over 10 random seeds for instances solved to optimality by both methods on all seeds, which include $27$ instances for GCP, $144$ for BPP, and $26$ for CVRP. Time (s): total solution time; Iter: number of CG iterations; MP/SP (s): master/subproblem time; $N_{\text{heu}}$/$N_{\text{ex}}$: number of columns found by the heuristic/exact pricer; $N_{\text{ref}}$: number of projection-based refinements.}\label{tab:refinement_results}
\centering
\begin{adjustbox}{max width=\textwidth}
\begin{tabular}{llrrrrrrr}
    \toprule
    & & \multicolumn{4}{c}{Geometric mean} & \multicolumn{3}{c}{Arithmetic mean} \\
    \cmidrule(lr){3-6} \cmidrule(lr){7-9}
    Problem & Method & Time (s) & Iter & MP (s) & SP (s) & $N_{\text{heu}}$ & $N_{\text{ex}}$ & $N_{\text{ref}}$ \\
    \midrule
    \multirow{2}{*}{GCP}  & With Refinement & \textbf{2.19}  & \textbf{65.04}  & 0.77  & 0.96  & 107.28 & 40.04  & 10.45 \\
                          & No Refinement   & 2.73           & 77.23           & 1.21  & 1.04  & 153.47 & 55.63  & 0.00 \\
    \midrule
    \multirow{2}{*}{BPP}  & With Refinement & \textbf{28.73} & \textbf{495.74} & 27.23 & 0.90  & 0.00   & 542.83 & 43.77 \\
                          & No Refinement   & 33.75          & 512.84          & 32.30 & 0.93  & 0.00   & 562.95 & 0.00 \\
    \midrule
    \multirow{2}{*}{CVRP} & With Refinement & \textbf{66.45} & \textbf{120.35} & 0.88  & 65.30 & 130.28 & 6.00   & 18.85 \\
                          & No Refinement   & 75.79          & 146.06          & 1.17  & 74.29 & 167.30 & 5.79   & 0.00 \\
    \bottomrule
    \end{tabular}
\end{adjustbox}
\end{table}

\begin{figure}[!tb]
    \centering
\includegraphics[width=0.9\linewidth]{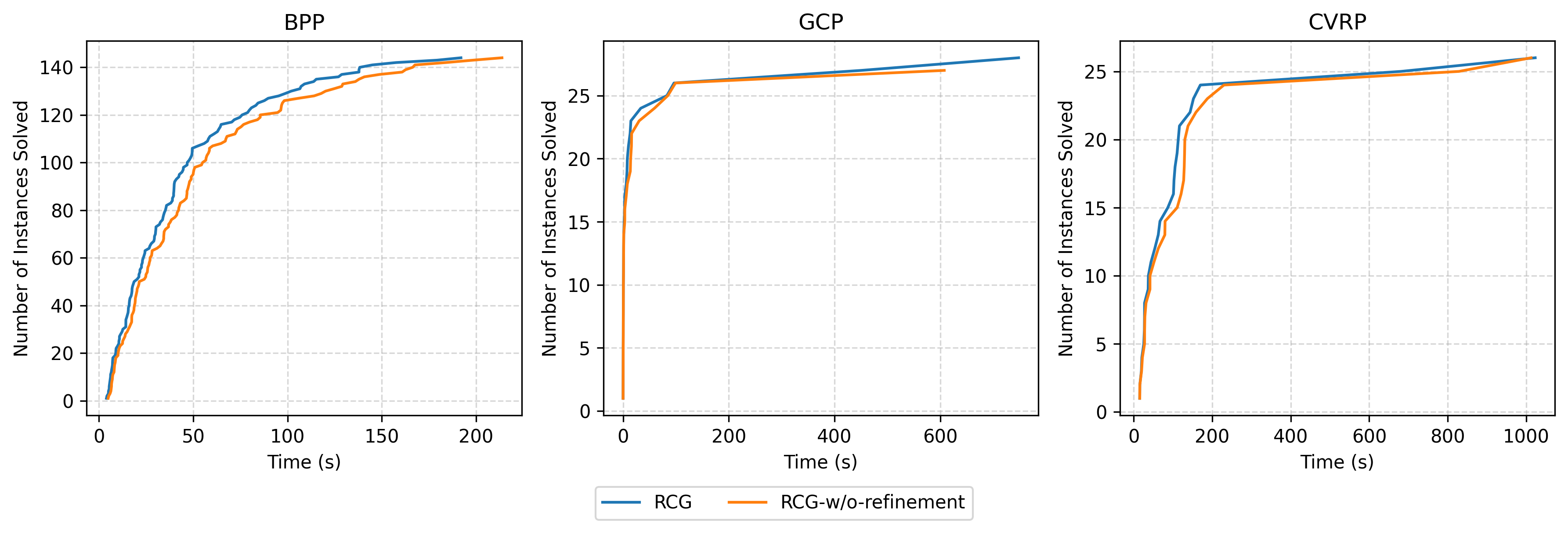}
\caption{Cumulative number of instances solved to optimality on all random seeds versus solution time (geometric mean across all random seeds) for the RCG method with and without refinement.}\label{fig:refinement_performance_profile_gmean}
\end{figure}

The efficacy of the refinement mechanism is further corroborated by the results in Figure~\ref{fig:refinement_performance_profile_gmean}. For each variant, we consider the instances solved to optimality on all random seeds and compute the geometric mean of the solution time of each instance across the seeds. These plots illustrate that the RCG method, equipped with refinement, generally outpaces the variant without refinement. Specifically, on the BPP, the RCG with refinement solves instances faster and achieves full completion earlier than the unrefined version. For the GCP, while the solving curves are initially comparable, the refined RCG eventually solves one more instance. Finally, on the CVRP, the refined RCG demonstrates a higher initial solving rate, as evidenced by its dominant position in the early stages of the cumulative solving curve.

\subsection{Evaluation of Adaptive Penalty}

To evaluate the efficacy of our adaptive stabilization strategy, we compare three ML-based stabilization variants. All three utilize FCNN-based dual predictions and the dual refinement mechanism, but they differ in how the stabilization parameter $\epsilon$ is updated: 
\begin{itemize}
    \item RCG-fixed: Initializes $\epsilon=0.5$ and maintains this value until no improving column can be found, at which point $\epsilon$ is set to $0$ to prove optimality.
    \item RCG-halved: Initializes $\epsilon=0.5$ and reduces it by half whenever the pricing subproblem fails to find an improving column. The process reverts to standard CG once $\epsilon$ falls below $10^{-4}$.
    \item RCG-adaptive (Proposed): Initializes $\epsilon=0.5$ and then dynamically updates $\epsilon$ based on the magnitude of the negative reduced cost $\lambda^*$ in each iteration, as defined in Eq.~\eqref{eq:epsilon}.
\end{itemize}

\begin{table}[!tb]
\caption{Performance comparison of RCG with adaptive stabilization against ablated variants. Results are averaged over 10 random seeds for instances solved to optimality by all methods on all seeds, which include $27$ instances for GCP, $144$ for BPP, and $24$ for CVRP. Time (s): solution time; Iter: number of CG iterations; MP/SP (s): master/subproblem time; $N_{\text{heu}}$/$N_{\text{ex}}$: number of columns found by the heuristic/exact pricer.}\label{tab:adaptive_ablation}
\centering
\begin{adjustbox}{max width=\textwidth}
\begin{tabular}{llrrrrrr}
\toprule
& & \multicolumn{4}{c}{Geometric mean} & \multicolumn{2}{c}{Arithmetic mean} \\
\cmidrule(lr){3-6} \cmidrule(lr){7-8}
Problem & Ablation & Time (s) & Iter & MP (s) & SP (s) & $N_{\text{heu}}$ & $N_{\text{ex}}$ \\ 
\midrule
\multirow{3}{*}{GCP}  & Adaptive & \textbf{2.19}  & \textbf{65.04}  & 0.77  & 0.96  & 107.28 & 40.04 \\
                      & Halved   & 7.60           & 127.72          & 1.62  & 4.95  & 91.08  & 108.73 \\
                      & Fixed    & 5.34           & 126.05          & 1.69  & 2.64  & 158.93 & 93.09 \\
\midrule
\multirow{3}{*}{BPP}  & Adaptive & \textbf{28.73} & \textbf{495.74} & 27.23 & 0.90  & 0.00   & 542.83 \\
                      & Halved   & 41.56          & 658.47          & 39.69 & 1.20  & 0.00   & 700.38 \\
                      & Fixed    & 36.19          & 634.83          & 34.41 & 1.16  & 0.00   & 678.18 \\
\midrule
\multirow{3}{*}{CVRP} & Adaptive & \textbf{53.82} & \textbf{114.53} & 0.81  & 52.82 & 123.90 & 5.44 \\
                      & Halved   & 70.05          & 120.10          & 0.86  & 68.97 & 111.05 & 18.91 \\
                      & Fixed    & 58.40          & 137.34          & 0.93  & 57.28 & 151.68 & 5.85 \\
\bottomrule
\end{tabular}
\end{adjustbox}
\end{table}

Table~\ref{tab:adaptive_ablation} summarizes the performance of these three variants in terms of geometric means for solution time and CG iterations. RCG-adaptive consistently achieves the lowest solution time and the fewest CG iterations across all three problem classes. Averaged over the three problem classes, the adaptive strategy reduces the number of iterations by approximately $26\%$ and the solution time by approximately $42\%$ relative to RCG-halved. When compared to RCG-fixed, the adaptive strategy yields a $29\%$ reduction in iterations and a $29\%$ reduction in time. These results demonstrate the efficacy of the proposed adaptive strategy in modulating the stabilization intensity.

For the GCP and CVRP, the number of CG iterations is not always strongly correlated with solution time. Notably, while RCG-halved performs reasonably well in terms of iteration counts on the CVRP, its total solution time is significantly higher than the other methods. This discrepancy arises because RCG-halved requires more frequent calls to the exact pricer to confirm that no improving columns exist before reducing $\epsilon$. These exact calls are computationally expensive and dominate the total solution time. In contrast, on the BPP, the reduction in CG iterations is strongly correlated with the improvement in solution time, as the knapsack pricing subproblem is solved efficiently via dynamic programming.

\subsection{Comparison to State-of-the-Art Methods}\label{sec:exp-sota}

We evaluate the performance of our RCG method against several state-of-the-art stabilization methods and standard CG. Specifically, we include the following methods in our comparison: 
\begin{itemize}
    \item RCG: Our proposed method utilizing FCNN-based dual solution prediction with the adaptive stabilization and projection-based refinement mechanism.
    \item ASCG~\citep{shenadaptive}: An adaptive stabilization method that, unlike RCG, does not refine infeasible ML predictions. Furthermore, its stabilization scheme is restricted to problems with uniform column costs (GCP and BPP).
    \item SCG-ML~\citep{kraul2023scg}: An early ML-based approach for dual estimation. It initializes $\epsilon = 0.5$ and uses a step-wise reduction (halving $\epsilon$ whenever no improving columns are identified).
    \item SCG~\citep{DuSCG}: The classical stabilized CG method that uses the dual solution from the previous iteration as the stability center, with $\epsilon$ also managed via a step-wise reduction.
    \item CG: The standard CG procedure without stabilization.
\end{itemize}

Table~\ref{tab:existing} presents the results generated by these methods. Overall, our RCG method achieves the lowest solution times and the fewest iterations across all problem classes. Notably, compared to the standard CG, RCG achieves an average iteration reduction of approximately $35\%$ and a $38\%$ reduction in total solution time. These results highlight the effectiveness of our RCG method as a stabilization technique for accelerating the CG process. 

\begin{table}[!tb]
\caption{Performance comparison of RCG against state-of-the-art stabilization methods and standard CG. Results are geometric means over 10 random seeds for instances solved to optimality by all methods on all seeds~(ASCG is not applicable to CVRP), which include $27$ instances for GCP, $144$ for BPP, and $25$ for CVRP. Time (s): solution time; Iter: number of CG iterations; MP/SP (s): master and pricing subproblem solution times, respectively.}\label{tab:existing}
\centering
\begin{adjustbox}{max width=\textwidth}
\begin{tabular}{lccccccccc}
\toprule
\multirow{2}{*}{Method} 
& \multicolumn{3}{c}{Time (s)} 
& \multicolumn{3}{c}{Iter} 
& \multicolumn{3}{c}{MP (s) / SP (s)} \\
\cmidrule(lr){2-4}\cmidrule(lr){5-7}\cmidrule(lr){8-10}
& GCP & BPP & CVRP 
& GCP & BPP & CVRP 
& GCP & BPP & CVRP \\
\midrule
RCG    & \textbf{2.19} & \textbf{28.73} & \textbf{59.56} & \textbf{65.04} & \textbf{495.74} & \textbf{117.96} & 0.77 / 0.96 & 27.23 / 0.90 & 0.85 / 58.50 \\
ASCG   & 2.73 & 33.75 & ---   & 77.23 & 512.84 & ---    & 1.21 / 1.04 & 32.30 / 0.93 & --- / --- \\
SCG-ML & 7.53 & 41.73 & 98.05 & 90.75 & 592.75 & 194.06 & 1.20 / 5.00 & 40.10 / 1.08 & 1.77 / 95.89 \\
SCG    & 5.46 & 42.75 & 86.00 & 99.62 & 823.03 & 146.28 & 2.18 / 2.29 & 40.69 / 1.49 & 1.05 / 84.70 \\
CG     & 5.19 & 40.23 & 83.62 & 94.36 & 752.82 & 192.84 & 2.11 / 2.14 & 38.29 / 1.37 & 1.34 / 82.04 \\
\bottomrule
\end{tabular}
\end{adjustbox}
\end{table}
While ASCG demonstrates competitive performance on the GCP and BPP, its adaptive rule is restricted to problems with uniform column costs and is not applicable to the heterogeneous cost structure of the CVRP. Our general adaptive rule overcomes this limitation. Notably, extending ASCG with this general rule is equivalent to RCG without refinement, reported as ``No Refinement'' in Table~\ref{tab:refinement_results}. SCG-ML reduces iteration counts on the GCP and BPP; however, its solution time exceeds that of standard CG on all three problems. On the GCP and CVRP, the additional time is spent in pricing: as discussed for RCG-halved, the step-wise reduction lowers $\epsilon$ only after the pricer fails to find an improving column, which requires more frequent calls to the expensive exact pricer. On the BPP, where pricing is cheap, the additional time instead stems from the master problem. Finally, while SCG reduces the number of iterations for the CVRP, its reliance on the previous dual iterate as a stability center is less effective for the GCP and BPP compared to ML-based predictions.

\subsection{Branch-and-Price on CVRP}

\begin{table}[!tb]\centering\small\setlength{\tabcolsep}{4pt}
\caption{B\&P on CVRP: performance comparison of RCG against state-of-the-art stabilization methods and standard CG. Geometric means over the 12 instances solved to integer optimality by all methods on all 10 seeds; root-node statistics are reported for the same instances. Time (s): solution time; Iter: number of CG iterations; MP/SP (s): master and pricing subproblem solution times, respectively. Best in bold.}\label{tab:bp-tree}
\begin{adjustbox}{max width=\textwidth}
\begin{tabular}{lrrrrrrrr}\toprule
 & \multicolumn{4}{c}{Root node} & \multicolumn{4}{c}{Whole B\&P tree}\\
\cmidrule(lr){2-5}\cmidrule(lr){6-9}
Method & Time (s) & Iter & MP (s) & SP (s) & Time (s) & Iter & MP (s) & SP (s)\\\midrule
CG & 25.8 & 115.7 & 0.4 & 25.3 & 116.9 & 720.3 & 3.6 & 112.3\\
SCG & 22.9 & 108.0 & 0.4 & 22.5 & 114.0 & 715.2 & 3.3 & 109.8\\
SCG-ML & 25.9 & 127.1 & 0.5 & 24.4 & 115.5 & 715.4 & 3.6 & 109.0\\
RCG & \textbf{21.3} & \textbf{76.7} & \textbf{0.3} & \textbf{20.2} & \textbf{113.6} & \textbf{650.2} & \textbf{2.9} & \textbf{107.7}\\
\bottomrule
\end{tabular}
\end{adjustbox}
\end{table}
To evaluate whether RCG's benefits extend to integer optimization, we integrate it into a branch-and-price (B\&P) algorithm for the CVRP. All CG components remain identical to those in our previous experiments, including the FCNN dual prediction, pricing algorithms (heuristic labeling followed by exact labeling), and stabilization settings. We use edge branching, best-bound node selection, rounded distances, and a free fleet. Stabilization is only applied at the root node, and child nodes use standard CG, as they typically require few iterations. Each run has a time limit of $3{,}600$ seconds. Of the $28$ instances, we report results on the $12$ that are solved to integer optimality by all methods across 10 seeds.

Table~\ref{tab:bp-tree} reports results for the root node and for the whole B\&P tree. All methods obtain the same root LP bound. At the root node, RCG achieves the shortest solution time ($21.3$~s), a reduction of $17.2\%$ relative to CG and $6.9\%$ relative to SCG, the strongest baseline. It also requires $29.0$--$39.7\%$ fewer CG iterations than the other methods. Over the whole B\&P tree, RCG requires $9.1$--$9.7\%$ fewer CG iterations than the other methods and achieves the lowest runtime ($113.6$~s), although its time advantage narrows to $0.3$--$2.8\%$. The smaller runtime gain reflects the fact that stabilization is restricted to the root, whereas most computation occurs at child nodes solved by standard CG.

\section{Conclusion}\label{sec:conclusion}

In this paper, we presented RCG, a machine learning-based approach designed to accelerate column generation through dual solution prediction and refinement. The core of this method addressed the issues of dual instability in CG. By employing a stabilized dual formulation, we utilized machine learning-based reference points to guide the search process toward high-quality dual regions. To enhance machine learning predictions, we introduced a refinement mechanism that utilized iterative projections to map infeasible dual predictions back into the feasible dual region. By maintaining a feasible stability center as new columns were generated, RCG ensured an effective attraction direction, which enhanced the convergence of the dual solutions.

Furthermore, we developed a generalized adaptive strategy to modulate the stabilization strength throughout the optimization process. This approach overcame the limitations of previous adaptive schemes that were restricted to problems with uniform column costs, such as the graph coloring problem. We demonstrated that the adaptive penalty parameter is upper-bounded by the relative optimality gap, providing a theoretical guarantee that the stabilization effect naturally decays as the solution converges toward optimality. This allowed the algorithm to benefit from machine learning guidance during early iterations while ensuring exact optimality in the final stages.

The empirical results across three diverse NP-hard combinatorial optimization problems, namely graph coloring,  bin packing,  and capacitated vehicle routing, demonstrated the versatility and competitiveness of the RCG method. Specifically, RCG addressed the limitations of existing stabilization techniques by handling dual infeasibility and extending adaptive rules to problems with heterogeneous column costs. RCG consistently outperformed state-of-the-art stabilization methods, substantially reducing both the iteration counts and the total solution time in the CG process.

Future research will investigate whether machine learning-based dual predictions for CG stabilization can be further enhanced by targeting interior points, such as the analytic or Chebyshev centers. Additionally, architectural enhancements to graph neural networks will be explored to improve generalization performance across diverse problem topologies.

\section*{Acknowledgements}
\noindent This work was partially supported by the Australian Research Council through Discovery Project DP250103251. We used Claude to improve the language of the manuscript; we reviewed and edited all suggested text and take full responsibility for the content of the paper.

\bibliographystyle{elsarticle-harv}
\bibliography{reference}

\newpage
\appendix
\setcounter{table}{0}
\setcounter{figure}{0}

\section{List of Notations}

    \begin{tabular}{lll}
    \toprule
    \multirow{2}{*}{Relaxed Dual Problem (RDP)} &  $z$ & Objective value of the RDP  \\
                                                   & $\pi$ & Dual variables or dual solution\\
    \midrule
    \multirow{2}{*}{Stabilized RDP (S-RDP)}      & $\pi^\epsilon$ & Dual variables or dual solution\\
                                                 & $\hat{\pi}$  &  Predicted optimal dual variables or solution\\
    \midrule
    \multirow{7}{*}{Pricing Problem}             
                                                 & $\lambda^*$ & The minimum reduced cost w.r.t. $\pi^{\epsilon}$\\
                                                 & $j^*$ & The column w.r.t.~$\lambda^*$ \\
                                                 & $c_{j^*}$ & The cost coefficient of the column $j^*$ \\
                                                 & $\lambda^h$ & The reduced cost of a heuristic solution \\
                                                 & $j^h$ & The column w.r.t.~$\lambda^h$ \\
                                                 & $c_{j^h}$ & The cost coefficient of the column $j^h$ \\
                                                 & $\lambda_j$ & Reduced cost of column $j$\\
                                                 
    \midrule
    \multirow{4}{*}{Others}                      & $L$ & Lower bound \\
                                                 & $g$ & Relative optimality gap \\
                                                 & $\epsilon$ & Penalty parameter \\
                                                 & $\hat{\pi}'$ & The projected predicted dual variables or solution\\
    \bottomrule
    \end{tabular}

\section{Pseudocode}\label{appendix-pseudocode}

\subsection{Random Sampling of Feasible Columns for Statistical Feature Extraction}
In Algorithm~\ref{alg:statsample}, we show the pseudocode of the random sampling method employed to sample feasible columns for feature extraction. 
\begin{algorithm}[h] 
\caption{Random Sampling of Feasible Columns for Statistical Feature Extraction}\label{alg:statsample}
\SetKwInput{KwInput}{Input}                %
\SetKwInput{KwOutput}{Output}              %

\DontPrintSemicolon
  \KwInput{Instance data\newline
  $N:$ sample size;}
  \KwOutput{A set of randomly sampled solutions}
    \For{n $\leftarrow$ 1 to N}{
    Initialize a candidate set\\
    \While{candidate set is not empty }
    {
        Randomly select an item from the set of candidates \\
        Update the candidate set\\
    }
}
\end{algorithm}

\subsection{Refined Column Generation (RCG) with Adaptive Stabilization}
In Algorithm~\ref{alg:refinescg}, we show the complete pseudocode of our proposed approach. 
\begin{algorithm}[h] 
\caption{Refined Column Generation (RCG) with Adaptive Stabilization}\label{alg:refinescg}
\SetKwInput{KwInput}{Input}   
\SetKwInput{KwOutput}{Output}              

\DontPrintSemicolon
  \KwInput{$\mathcal{ML}$: an offline-trained ML model;\newline
           $F$: Feature set extracted from test instance;       
           }
    ML prediction $\hat{\pi}\leftarrow \mathcal{ML}$(F)\\
    Initialize penalty term $\epsilon=0.5$\\
    Initialize column set $J$\\
    \If{$\hat{\pi}$ violates constraints corresponding to $J$}
    {Solve projection problem to obtain $\hat{\pi}'$\\
    Set $\hat{\pi} = \hat{\pi}'$}
    
    \While{CG not terminated}
    {
    Compute $\pi^\epsilon$ by solving S-RDP\\
    Compute minimum negative reduced cost $\lambda^*$ by solving pricing problem \\    
    Add an identified column $j^*$ to $J$ if $\lambda^* < 0$\\
    Assess the feasibility of $\hat{\pi}$ \\
    \If { $\hat{\pi}$ violates any constraints}  
    {Solve projection problem to obtain $\hat{\pi}'$\\
    Set $\hat{\pi} = \hat{\pi}'$}
    \eIf{$\lambda^* < 0$ and $\epsilon \neq 0$}
     {Adaptively update $\epsilon$ using Eq.~\eqref{eq:epsilon}} 
     {Set $\epsilon = 0$, reduce S-RDP to a standard RDP}
    }
\end{algorithm}

\newpage

\section{Proofs}\label{appendix-proofs}

\begin{theoremrepeat}{theorem:analytic}
Let $\boldsymbol{\hat{\pi}} \in \Pi(\tilde{J})$ violate the new constraint, i.e., $\mathbf{a}_{j^*}^\top \boldsymbol{\hat{\pi}} > c_{j^*}$. Then the unique solution of the QP \eqref{eq:quadratic} is
\begin{equation}\tag{\ref{eq:waterfill}}
    \boldsymbol{\hat{\pi}}' = \max\big( \boldsymbol{\hat{\pi}} - \mu^* \mathbf{a}_{j^*},\ \mathbf{0} \big),
\end{equation}
where the maximum is taken component-wise and $\mu^* > 0$ is a root of the continuous, piecewise-linear and nonincreasing function
\begin{equation}\tag{\ref{eq:phi}}
    \varphi(\mu) = \sum_{i \in \mathcal{V}} a_{ij^*} \max\big(\hat{\pi}_i - \mu\, a_{ij^*},\ 0\big) - c_{j^*}, \qquad \mu \geq 0.
\end{equation}
Moreover, the new constraint is active at the refined point, $\mathbf{a}_{j^*}^\top \boldsymbol{\hat{\pi}}' = c_{j^*}$.
\end{theoremrepeat}

\proof{}
Consider projecting $\boldsymbol{\hat{\pi}}$ onto the region $\mathcal{Q} = \{ \boldsymbol{\pi} \geq \mathbf{0} \mid \mathbf{a}_{j^*}^\top \boldsymbol{\pi} \leq c_{j^*} \}$, which keeps only the new constraint and the nonnegativity bounds. Attaching a multiplier $\mu \geq 0$ to the new constraint gives the Lagrangian subproblem, which separates into one scalar problem per row:
\begin{align*}
    &\min_{\boldsymbol{\pi} \geq \mathbf{0}} \ \tfrac{1}{2} \|\boldsymbol{\pi} - \boldsymbol{\hat{\pi}}\|_2^2 + \mu \big( \mathbf{a}_{j^*}^\top \boldsymbol{\pi} - c_{j^*} \big) \\
    &\quad = \sum_{i \in \mathcal{V}} \min_{\pi_i \geq 0} \Big[ \tfrac{1}{2} (\pi_i - \hat{\pi}_i)^2 + \mu\, a_{ij^*} \pi_i \Big] - \mu\, c_{j^*}.
\end{align*}
Each scalar objective is a convex quadratic in $\pi_i$. Setting its derivative to zero and then imposing $\pi_i \geq 0$ gives
\begin{align*}
    \frac{\mathrm{d}}{\mathrm{d}\pi_i} \Big[ \tfrac{1}{2} (\pi_i - \hat{\pi}_i)^2 + \mu\, a_{ij^*} \pi_i \Big]
        &= \pi_i - \hat{\pi}_i + \mu\, a_{ij^*} = 0 \\
    \Longrightarrow\quad \pi_i &= \hat{\pi}_i - \mu\, a_{ij^*} && \text{(unconstrained minimizer)} \\
    \Longrightarrow\quad \pi_i(\mu) &= \max\big( \hat{\pi}_i - \mu\, a_{ij^*},\ 0 \big) && \text{(with } \pi_i \geq 0\text{)},
\end{align*}
since, when $\hat{\pi}_i - \mu\, a_{ij^*} < 0$, the objective is increasing on $[0, \infty)$ and its minimum over $\pi_i \geq 0$ is attained at $\pi_i = 0$. In vector form, for a given $\mu$,
\[
    \boldsymbol{\pi}(\mu) = \max\big( \boldsymbol{\hat{\pi}} - \mu\, \mathbf{a}_{j^*},\ \mathbf{0} \big),
\]
that is, the duals are decreased along $\mathbf{a}_{j^*}$ by $\mu$ and negative entries are set to zero. It remains to choose $\mu$. By definition, $\varphi(\mu) = \mathbf{a}_{j^*}^\top \boldsymbol{\pi}(\mu) - c_{j^*}$ measures the violation of the new constraint at $\boldsymbol{\pi}(\mu)$. Each term of $\varphi$ is continuous and nonincreasing in $\mu$, with $\varphi(0) = \mathbf{a}_{j^*}^\top \boldsymbol{\hat{\pi}} - c_{j^*} > 0$ and $\varphi(\mu) = -c_{j^*} < 0$ once all entries in $\mathcal{V}_{j^*}$ have reached zero. By the intermediate value theorem, $\varphi$ has a root $\mu^* > 0$. The pair $(\boldsymbol{\pi}(\mu^*), \mu^*)$ satisfies the KKT conditions of the projection onto $\mathcal{Q}$: $\boldsymbol{\pi}(\mu^*)$ minimizes the Lagrangian, it satisfies the new constraint, and complementary slackness holds because $\varphi(\mu^*) = 0$. Since the problem is convex, $\boldsymbol{\pi}(\mu^*)$ is the projection of $\boldsymbol{\hat{\pi}}$ onto $\mathcal{Q}$, and the new constraint is active there, $\mathbf{a}_{j^*}^\top \boldsymbol{\pi}(\mu^*) = c_{j^*}$.

This also solves \eqref{eq:quadratic}, whose feasible set $\Pi(J) \subseteq \mathcal{Q}$ is additionally restricted by the old constraints. Since $\mu^* > 0$ and $\mathbf{a}_{j^*} \geq \mathbf{0}$, the refinement only decreases dual values, $\mathbf{0} \leq \boldsymbol{\pi}(\mu^*) \leq \boldsymbol{\hat{\pi}}$, and since every old column satisfies $\mathbf{a}_k \geq \mathbf{0}$, we obtain $\mathbf{a}_k^\top \boldsymbol{\pi}(\mu^*) \leq \mathbf{a}_k^\top \boldsymbol{\hat{\pi}} \leq c_k$ for all $k \in \tilde{J}$. Thus $\boldsymbol{\pi}(\mu^*) \in \Pi(J)$. Being the closest point to $\boldsymbol{\hat{\pi}}$ in the larger set $\mathcal{Q}$, it is also the closest point in $\Pi(J)$, so $\boldsymbol{\hat{\pi}}' = \boldsymbol{\pi}(\mu^*)$, which is \eqref{eq:waterfill}; uniqueness follows from the strong convexity of the objective.

\endproof

\begin{theoremrepeat}{theorem:penalty}
    Let $\boldsymbol{\pi}^{\epsilon}$ and $\boldsymbol{\pi}^*$ be the optimal solutions to the S-RDP and the standard RDP, respectively. The adaptive penalty parameter $\epsilon$, defined in Eq.~\eqref{eq:epsilon}, satisfies:
    \begin{equation}\tag{\ref{eq:bound}}
        0 \leq \epsilon \leq g,
    \end{equation}
    where $g = 1 - L(\boldsymbol{\pi}^{\epsilon})/z(\boldsymbol{\pi}^*)$ is the relative optimality gap.
\end{theoremrepeat}

\proof{}
First, we establish the lower bound. By definition, if $\lambda^* \geq 0$, then $\epsilon = 0$. If $\lambda^* < 0$, then since $c_{j^*} > 0$, we have $\epsilon = \lambda^* / (\lambda^* - c_{j^*}) > 0$. Thus, $\epsilon \geq 0$ holds in all cases.

Next, we establish the upper bound for the case where $\lambda^* < 0$. We can rewrite the expression for $\epsilon$ as:
\begin{equation*}
    \epsilon = \frac{\lambda^*}{\lambda^* - c_{j^*}} = \frac{(\lambda^* - c_{j^*}) + c_{j^*}}{\lambda^* - c_{j^*}} = 1 - \frac{c_{j^*}}{c_{j^*} - \lambda^*}.
\end{equation*}
Let $\lambda_j = c_j - \sum_{i \in \mathcal{V}} a_{ij}\pi^{\epsilon}_i$ be the reduced cost of column $j$, so that $\sum_{i \in \mathcal{V}} a_{ij} \pi^{\epsilon}_i = c_j - \lambda_j$. The ratio in Farley's bound is thus $c_j / (c_j - \lambda_j)$. Since $j^*$ is the index achieving the minimum reduced cost $\lambda^*$ among all columns $j \in \mathcal{J}$, it follows that:
\begin{equation*}
    \frac{c_{j^*}}{c_{j^*} - \lambda^*} \geq \min_{j \in \mathcal{J}} \left\{ \frac{c_j}{c_j - \lambda_j} \right\}.
\end{equation*}
Substituting this into the expression for $\epsilon$ yields:
\begin{equation*}
    \epsilon \leq 1 - \min_{j \in \mathcal{J}} \left\{ \frac{c_j}{c_j - \lambda_j} \right\} = 1 - \frac{L(\boldsymbol{\pi}^{\epsilon})}{z(\boldsymbol{\pi}^{\epsilon})}.
\end{equation*}
Because $\boldsymbol{\pi}^{\epsilon}$ is a feasible solution to the standard RDP and the RDP is a maximization problem, its objective value cannot exceed the optimal objective value $z(\boldsymbol{\pi}^*)$:
\begin{equation*}
    z(\boldsymbol{\pi}^{\epsilon}) \leq z(\boldsymbol{\pi}^*).
\end{equation*}
Consequently, we have:
\begin{equation*}
    \frac{L(\boldsymbol{\pi}^{\epsilon})}{z(\boldsymbol{\pi}^{\epsilon})} \geq \frac{L(\boldsymbol{\pi}^{\epsilon})}{z(\boldsymbol{\pi}^*)},
\end{equation*}
which implies:
\begin{equation*}
    \epsilon \leq 1 - \frac{L(\boldsymbol{\pi}^{\epsilon})}{z(\boldsymbol{\pi}^{\epsilon})} \leq 1 - \frac{L(\boldsymbol{\pi}^{\epsilon})}{z(\boldsymbol{\pi}^*)} = g.
\end{equation*}
This completes the proof that $0 \leq \epsilon \leq g$.
\endproof

\begin{corollaryrepeat}{corollary}
    Let $j^h \in \mathcal{J}$ be a column identified by a heuristic pricing method with reduced cost $\lambda^h$ and cost coefficient $c_{j^h}$. The penalty parameter $\epsilon$ derived from this column according to Eq.~\eqref{eq:epsilon} satisfies $0 \leq \epsilon \leq g$, where $g$ is the relative optimality gap.  
\end{corollaryrepeat}
\proof{}
    We first consider the case where the heuristic fails to find an improving column, resulting in $\lambda^h \geq 0$. In this instance, $\epsilon = 0$ by definition in Eq.~\eqref{eq:epsilon}, and thus the bound holds.

    In the case where the heuristic identifies an improving column such that $\lambda^h < 0$, we have:
    \begin{equation*}
        \epsilon = \frac{\lambda^h}{\lambda^h - c_{j^h}} = \frac{(\lambda^h - c_{j^h}) + c_{j^h}}{\lambda^h - c_{j^h}} = 1 - \frac{c_{j^h}}{c_{j^h} - \lambda^h}.
    \end{equation*}
    By the definition of $\lambda^h$, the dual activity for column $j^h$ satisfies $\sum_{i \in \mathcal{V}} a_{ij^h} \pi_i^\epsilon = c_{j^h} - \lambda^h$. Thus, the ratio associated with the heuristic column is $c_{j^h}/(c_{j^h} - \lambda^h)$. Because $j^h$ is a member of the set of all potential columns $\mathcal{J}$, this ratio must be greater than or equal to the minimum ratio over all $j \in \mathcal{J}$:
    \begin{equation*}
        \frac{c_{j^h}}{c_{j^h} - \lambda^h} \geq \min_{j \in \mathcal{J}} \left\{ \frac{c_j}{c_j - \lambda_j} \right\}.
    \end{equation*}
    Applying this inequality to the expression for $\epsilon$ yields:
    \begin{equation*}
        \epsilon \leq 1 - \min_{j \in \mathcal{J}} \left\{ \frac{c_j}{c_j - \lambda_j} \right\} = 1 - \frac{L(\boldsymbol{\pi}^{\epsilon})}{z(\boldsymbol{\pi}^{\epsilon})}.
    \end{equation*}
    Following the same logic as the proof of Theorem~\ref{theorem:penalty}, since $\boldsymbol{\pi}^{\epsilon}$ is a feasible solution to the standard RDP, we have $z(\boldsymbol{\pi}^{\epsilon}) \leq z(\boldsymbol{\pi}^*)$. It follows that:
    \begin{equation*}
        \epsilon \leq 1 - \frac{L(\boldsymbol{\pi}^{\epsilon})}{z(\boldsymbol{\pi}^{\epsilon})} \leq 1 - \frac{L(\boldsymbol{\pi}^{\epsilon})}{z(\boldsymbol{\pi}^*)} = g.
    \end{equation*}
    Combined with the fact that $\epsilon > 0$ for $\lambda^h < 0$, we conclude that $0 \leq \epsilon \leq g$.
\endproof

\section{Formulations of the Master and Pricing Problems for the Three COPs}
\subsection{Graph Coloring Problem}\label{appendix:gcp}
The graph coloring problem seeks to assign the minimum number of colors to the vertices of a graph~$G(\mathcal{V}, \mathcal{E})$, such that no two adjacent vertices share the same color. Let $\mathcal{V}$ be the set of vertices and $\mathcal{E}$ the set of edges.  The LP relaxation of the restricted master problem for GCP can be formulated as follows:

\begin{subequations}
\begin{align}
(RMP):\min_{\mathbf{x}} & \sum _{s \in \mathcal{S}} x_s & \label{eq:gcpmpobj}\\
s.t. \; & {\sum_{s \in  \mathcal{S}_i}x_{s} \geq 1,} & \quad  \forall i \in \mathcal{V}, \label{eq:gcpmpcons1}\\
    & x_{s} \ge 0, & \quad \forall s \in \mathcal{S}. \label{eq:gcpmpcons3}
\end{align}
\end{subequations}

Here, $\mathcal{S}$ denotes the subset of all possible maximal independent sets (MISs) in graph $G$ and $\mathcal{S}_i$ the set of MISs that include vertex $i$. $s$ represents a specific MIS associated with a decision variable $x_s$. The objective~\eqref{eq:gcpmpobj} minimizes the number of selected MISs, while constraint~\eqref{eq:gcpmpcons1} ensures that each vertex is covered by at least one MIS.
In the context of column generation, the RDP for the GCP is defined as:
\begin{subequations}
\begin{align}\label{model:GCPdualRMP}
 (RDP):   \max_{{\pi}} & \sum_{i \in \mathcal{V}} \pi_i \\
        s.t. \;& \sum_{i \in s} \pi_i \leq 1, &  \forall s \in \mathcal{S},  \label{eq:gcpsdualcut}\\
             & \pi_i \ge 0,       & \forall i\in \mathcal{V}. 
\end{align} 
\end{subequations}

The dual variables $\pi_i$ correspond to the coverage constraints in the primal problem, and the pricing problem (PP) of the GCP can be formulated as:
\begin{subequations}
\begin{align}
  (PP):  \max_{v} & \sum_{i \in \mathcal{V}} \pi_i \cdot v_i \\
        s.t. \; &  v_i + v_j \leq 1 &  \forall (i, j) \in \mathcal{E},  \label{eq:gcp-subcon}\\
             & v_i \in \{0, 1\},       & \forall i\in \mathcal{V}. 
\end{align} 
\end{subequations}
This pricing problem identifies a maximum-weight independent set that potentially improves the objective value of the RMP. 
\subsection{Bin Packing Problem}\label{appendix:bpp}
The bin packing problem (BPP) aims to place a set of given items of specified weights in the minimum number of bins within their capacity limits. We are given bins of uniform capacity $W$, and a set of items $i \in \mathcal{V}$, each with a nonnegative weight $w_i$. The LP relaxation of the RMP for BPP is expressed as:
\begin{subequations}
\begin{align}
(RMP): \min_{\mathbf{x}} & \sum _{p \in \mathcal{P}} x_p & \label{eq:BBPCGobj}\\
 s.t. & \sum_{p \in \mathcal{P}_i} x_p \geq 1,  & \forall i \in \mathcal{V},\label{eq:bppsetcons}\\
&  x_p \ge 0,   & \forall p \in \mathcal{P}. 
\end{align}
\end{subequations}
Here, $\mathcal{P}$ denotes the subset of all possible patterns to pack items in a bin and $\mathcal{P}_i$ the set of packing patterns that include item $i$. Each pattern $p$ is associated with a decision variable $x_p$, which represents the usage of pattern $p$. The objective function~\eqref{eq:BBPCGobj} aims to minimize the total number of packing patterns used, while the constraint~\eqref{eq:bppsetcons} ensures that every item is covered in at least one of the selected packing patterns. 
Similar to GCP, the RDP of BPP is defined as
\begin{subequations}
\begin{align}\label{model:BPPdualRMP}
   (RDP): \max_{{\pi}} & \sum_{i \in \mathcal{V}} \pi_i \\
        s.t. & \sum_{i \in p} \pi_i \leq 1, &  \forall p \in \mathcal{P},  \label{eq:bppsdualcut}\\
             & \pi_i \ge 0,       & \forall i\in \mathcal{V}. 
\end{align}
\end{subequations}
The PP for BPP in CG is a knapsack problem, which can be solved to generate a packing pattern $p$.
\begin{subequations}
\begin{align}
    (PP):\max_{v} & \sum_{i \in \mathcal{V}} \pi_i v_i \\
        s.t. &  \sum_{i \in \mathcal{V}} w_i v_i \leq W,  \label{eq:bpp-subcon}\\
             & v_i \in \{0, 1\},       & \forall i\in \mathcal{V}. 
\end{align}
\end{subequations}

The constraint~\eqref{eq:bpp-subcon} is a capacity constraint that ensures the total weight of the packed items does not exceed the given capacity $W$.  
\subsection{Capacitated Vehicle Routing Problem}\label{appendix:cvrp}
The capacitated vehicle routing problem (CVRP) seeks a set of routes of minimum total distance that serve all customers, where each route starts and ends at the depot and respects the vehicle capacity. We are given a set of vehicles with uniform capacity $Q$, a set of customers $\mathcal{V} = \{1,\dots,n\}$, each with a nonnegative demand $q_i$, and a depot denoted by $0$. Let $\mathcal{V}_0 = \mathcal{V} \cup \{0\}$. The problem is defined on a complete undirected graph $G(\mathcal{V}_0,\mathcal{E})$, where $c_{ij}$ denotes the travel distance between nodes $i, j \in \mathcal{V}_0$. Let $\mathcal{R}$ denote the set of feasible routes, i.e., routes that start and end at the depot and satisfy the capacity constraint, and let $\mathcal{R}_i \subseteq \mathcal{R}$ denote the set of routes that visit customer $i$. In addition, $c_r$ represents the total distance associated with the route $r$, while $x_r$ is the decision variable associated with route $r$.

The RMP of CVRP can be formulated as:
\begin{subequations}
\begin{align}
(RMP): \min_{\mathbf{x}} & \sum _{r \in \mathcal{R}} c_r x_r & \label{eq:CVRPCGobj}\\
 s.t. & \sum_{r \in \mathcal{R}_i} x_r \geq 1,  & \forall i \in \mathcal{V},\label{eq:cvrpsetcons}\\
&  x_r \ge 0,   & \forall r \in \mathcal{R}. 
\end{align}
\end{subequations}
The RDP of CVRP can be defined as:
\begin{subequations}
\begin{align}\label{model:cvrpdualRMP}
 (RDP):   \max_{{\pi}} & \sum_{i \in \mathcal{V}} \pi_i \\
        s.t. & \sum_{i\in r} \pi_i \leq c_r, &  \forall r \in \mathcal{R},  \label{eq:cvrpsdualcut}\\
        & \pi_i \ge 0, & \forall i\in \mathcal{V}.
\end{align}
\end{subequations}
The dual variable $\pi_i$ corresponds to constraints~\eqref{eq:cvrpsetcons} in the primal problem. Constraints~\eqref{eq:cvrpsdualcut} ensure that for every possible route $r$, the sum of the dual values of the customers this route covers (i.e., $i \in r$) does not exceed the total distance (or cost) of the route.

The pricing problem for CVRP is the elementary shortest path problem with resource constraints (ESPPRC). Let $\mathcal{A} = \{(i,j) : i,j \in \mathcal{V}_0,\ i \neq j\}$ be the set of arcs, and set $\pi_0 = 0$. The pricing problem is
\begin{subequations}
\begin{align}
  (PP):  \min_{{x}} & \sum_{(i,j) \in \mathcal{A}} (c_{ij} - \pi_i)x_{ij}\\
    s.t. & \sum_{i \in \mathcal{V}_0 \setminus \{j\}}x_{ij} = \sum_{i \in \mathcal{V}_0 \setminus \{j\}}x_{ji}  \label{cons:once} & \forall j \in \mathcal{V},  \\
         & \sum_{j \in \mathcal{V}}x_{0j} = \sum_{i\in \mathcal{V}}x_{i0} = 1 \label{cons:flow}, \\
         & \sum_{(i,j) \in \mathcal{A}} q_j x_{ij}  \leq Q,\label{cons:capacity}\\
         & \sum_{i, j\in S,\, i \neq j}x_{ij} \leq |S| - 1,   & S \subseteq \mathcal{V},\ |S| \geq 2, \label{cons:subtour} \\
         & x_{ij} \in \{0, 1\} & \forall (i,j) \in \mathcal{A},
\end{align}
\end{subequations}
where $q_0 = 0$.

Here, $x_{ij}$ is a binary variable indicating whether arc $(i,j)$, i.e., travel from vertex $i$ to vertex $j$, is part of the route. Because every visited customer $i$ has exactly one outgoing arc and $\pi_0 = 0$, the objective equals $c_r - \sum_{i \in r} \pi_i$, the reduced cost of route $r$. Constraints~\eqref{cons:once} enforce flow conservation, where the number of incoming arcs at each customer equals the number of outgoing arcs. Constraints~\eqref{cons:flow} enforce that the route must both depart from and return to the depot. Constraints~\eqref{cons:capacity} guarantee adherence to the capacity constraint. Constraints~\eqref{cons:subtour} eliminate subtours, so that all selected arcs form a single connected route through the depot. Together with~\eqref{cons:flow}, they also ensure that each customer is visited at most once. 

\end{document}